\documentclass[11pt,a4paper]{article}
\usepackage{amsmath,amssymb,amsthm,mathtools}
\usepackage[margin=2.5cm]{geometry}
\usepackage[colorlinks=true,linkcolor=blue,citecolor=blue]{hyperref}

\newtheorem{theorem}{Theorem}[section]
\newtheorem{lemma}[theorem]{Lemma}
\newtheorem{proposition}[theorem]{Proposition}
\newtheorem{corollary}[theorem]{Corollary}
\theoremstyle{definition}
\newtheorem{definition}[theorem]{Definition}
\theoremstyle{remark}
\newtheorem{remark}[theorem]{Remark}

\newcommand{\Rbb}{\mathbb{R}}
\newcommand{\nrm}[1]{\|#1\|}
\newcommand{\ip}[2]{\langle #1,\,#2\rangle}
\newcommand{\bv}{\mathbf v}
\newcommand{\bu}{\mathbf u}
\newcommand{\be}{\mathbf e}

\newcommand{\bn}{\mathbf n}
\newcommand{\bk}{\mathbf k}
\newcommand{\dd}{\mathrm d}
\newcommand{\curl}{\operatorname{curl}}
\newcommand{\dvg}{\operatorname{div}}
\newcommand{\Dom}{\mathcal D}
\newcommand{\Step}[1]{\par\smallskip\noindent\textbf{Step~#1.}\enspace}

\title{Global well-posedness of the viscous primitive equations\\ with a free surface at small Froude number}
\author{Peter Korn\thanks{Max Planck Institute for Meteorology, Hamburg, and Imperial College London.
\texttt{peter.korn@mpimet.mpg.de}}}
\date{}

\begin{document}
\maketitle

\begin{abstract}
%For establish the viscous primitive equations with a rigid lid, global well-posedness for arbitrary data is known. 
 We prove that the primitive equations with a linear free surface are globally well-posed for well-prepared data of arbitrary size when the Froude number is small. 
With a linear free surface two cancellations of the established rigid-lid theory are lost: the vertical velocity does not vanish at the top,
and the depth-averaged velocity is not divergence-free. The solution is bounded in $H^2$ uniformly in time and in the gravitational acceleration. The proof compares the
solution with the rigid-lid solution with the same data. The difference is forced by the time derivative of
the rigid-lid surface pressure divided by the gravitational acceleration, and on free-slip side walls the
pressure coupling cancels also in~$H^1$.
\end{abstract}



\section{Introduction}\label{sec:intro}
The primitive equations describe the large-scale motion of the ocean under the hydrostatic approximation.
Their mathematical theory was founded by Lions, Temam and Wang~\cite{LTW92}. Cao and Titi~\cite{CaoTiti07}
were the first to prove that, on a cylinder $M\times(-h,0)$ with a rigid lid, strong solutions exist globally
and are unique for all initial data in~$H^1$. Other proofs followed: Kobelkov~\cite{Kobelkov06}, Kukavica and
Ziane~\cite{KukavicaZiane07} for Dirichlet boundary conditions, and Hieber and Kashiwabara~\cite{HieberKashiwabara16}
in an $L^p$ setting. The rigid lid fixes the upper surface, and the surface pressure becomes a Lagrange
multiplier for the constraint that the depth-averaged velocity be divergence-free.

Computational ocean models do not use a rigid lid. In these models the surface elevation~$\eta$ is a prognostic
variable, and the pressure at $z=0$, divided by the reference density of the Boussinesq approximation, is
$g\eta$. In the linear free-surface formulation the domain stays fixed, the vertical velocity at the top equals
$\partial_t\eta$, and the elevation obeys
\[
\partial_t\eta+h\nabla\cdot\bar\bv=0 .
\]
For the free boundary problem of Lions, Temam and Wang, local existence with analytic data was proved
in~\cite{IKZ12}. Li and Liang~\cite{LiLiang24} proved global existence of strong solutions for a nonlinear free
surface and initial data close to the state of rest, without temperature and with a no-slip bottom. Global
results for data that are not small are not known to us.

With a free surface two cancellations of the rigid-lid theory are lost. First, the energy identity acquires a
cubic surface term, the flux of kinetic energy through the level $z=0$ with the velocity $\partial_t\eta$
(Proposition~\ref{prop:energy}). It is absent for a nonlinear free surface (Remark~\ref{rem:surface}). Second, the
barotropic mode is no longer divergence-free, and its equation is no longer the two-dimensional Navier--Stokes
equation. For large data at fixed~$g$ we know of no estimate that closes.

Both lost terms belong to the external gravity waves, whose speed $\sqrt{gh}$ is large compared with a typical
oceanic velocity $U$. The ratio of the two is the external Froude number
\[
\mathrm{Fr}:=\frac U{\sqrt{gh}} .
\]
In the open ocean $h\approx4000\,$m and $\sqrt{gh}\approx200\,$m/s, and currents are between $0.01$ and
$2\,$m/s. Hence $\mathrm{Fr}$ lies between $5\cdot10^{-5}$ and $10^{-2}$. On continental shelves, with
$h\approx100\,$m and tidal currents of about $1\,$m/s, we have $\mathrm{Fr}\approx0.03$. For balanced flow, a small
Froude number and a small surface displacement, which the linear free surface assumes, are the same small
parameter. With a horizontal length scale $L$ and the Rossby number $\mathrm{Ro}:=U/(fL)$, geostrophic balance
$g\nabla\eta\approx-f\bk\times\bv$ gives
\[
\frac\eta h\approx\frac{fUL}{gh}=\frac{\mathrm{Fr}^2}{\mathrm{Ro}}
\]
\cite[Ch.~5]{Vallis17}. Ocean models use the separation between $U$ and $\sqrt{gh}$. The rigid lid of
Bryan~\cite{Bryan69} eliminates the external gravity waves. Free-surface versions of this model were developed by
Killworth et al.~\cite{KillworthEtAl91} and, with an implicit time step for the barotropic mode, by Dukowicz and
Smith~\cite{DukowiczSmith94}. Split-explicit schemes integrate the external gravity waves with a short time
step~\cite{GriffiesEtAl01}.

Theorem~\ref{thm:froude} states that the primitive equations with a linear free surface are globally well-posed
when the Froude number is small. The initial data are well prepared and of arbitrary size. The time-independent
part of the heat source lies below a threshold set by the dissipation, and its transient part may be of any size.
For $g\ge g_0$, with $g_0$ depending on the data, the strong solution exists for all times, is unique, and is
bounded in $H^2$ uniformly in time and in~$g$. On a bounded time interval $[0,t_1]$ the solution exists for every
heat source when $g\ge g_{t_1}$ (Corollary~\ref{cor:finite}). To our knowledge, Theorem~\ref{thm:froude} is the
first global well-posedness result for the primitive equations with a free surface for data that are not close to
the state of rest.

The proof compares the free-surface solution with the solution $(\bu,\theta,p_s)$ of the rigid-lid problem with the
same data. This solution exists for all times by the theorem of Cao and Titi, which we adapt to our side-wall
conditions (Proposition~\ref{prop:rigid}). It is the balanced part of the flow, and the difference between the two
solutions contains the external gravity waves. The difference $\zeta:=\eta-p_s/g$ between the elevation and the
rigid-lid surface pressure divided by $g$ satisfies
\[
\partial_t\zeta+h\nabla\cdot(\bar\bv-\bar\bu)=-\frac1g\,\partial_tp_s .
\]
For well-prepared data the difference vanishes at $t=0$, and its only source is $-g^{-1}\partial_tp_s$. Both 
of the lost rigid-lid
cancellations concern the difference: the surface flux of kinetic energy is proportional to
$\nabla\cdot\bar\bv=\nabla\cdot(\bar\bv-\bar\bu)$, and the barotropic divergence is that of $\bv-\bu$. On side walls
with $\bv\cdot\bn=0$ and $\curl\bv=0$, the pressure coupling of the difference cancels in its energy estimate and
in its $H^1$ estimate. The terms linear in the difference have coefficients given by the rigid-lid solution, which
are integrable in time when the persistent heating is small. The quadratic terms are absorbed by the dissipation
while the difference is small in $H^1$, and for $g\ge g_0$ a continuity argument keeps it small for all times.
Global bounds for the free-surface solution then follow from those of the rigid-lid solution. This is the
structure of the low-Mach-number limit~\cite{KlainermanMajda81}, here with viscous dissipation and in the
anisotropic setting of the primitive equations. Rigid-lid limits of this type are known for shallow-water
systems~\cite{BreschMetivier10,BreschGisclonLin05,Wu14}.

Well-prepared data have a divergence-free depth-averaged velocity and an elevation equal to the rigid-lid surface
pressure divided by $g$. For other data the difference is of order one at $t=0$. Without rotation, the linearised
equations for the depth average $\bar\be$ of $\be:=\bv-\bu$ and for $\zeta$,
\[
\partial_t\bar\be+g\nabla\zeta-\nu_h\Delta\bar\be=0,\qquad\partial_t\zeta+h\nabla\cdot\bar\be=0,
\]
have solutions that oscillate at the frequencies $(gh\lambda_j)^{1/2}$, where $\lambda_j$ are the Neumann
eigenvalues of $-\Delta$ on $M$, and that are damped at rates independent of $g$. General data require filtering
these oscillations, in the manner of Schochet~\cite{Schochet94} and Gallagher~\cite{Gallagher98} for the
low-Mach-number limit. In the ocean, well-prepared data exclude external gravity waves of
order one, such as tides, storm surges and tsunamis. Only the external Froude number has to be small. The internal
Froude number $U/\sqrt{g'h}$, with the reduced gravity $g'\approx10^{-2}\,$m/s$^2$, is not small in general, and
Theorem~\ref{thm:froude} does not require it to be small, because the buoyancy coupling is estimated without a
smallness condition. 

The cancellation of the pressure coupling in $H^1$ depends on the side-wall condition. It holds for $\bv\cdot\bn=0$
and $\curl\bv=0$. Under the condition $\partial_{\bn}\bv\times\bn=0$ of Cao and Titi it leaves a boundary term of
size $g$ times the curvature of the wall, and the argument does not close on curved walls (Remark~\ref{rem:walls}).
For the rigid lid both conditions give global strong solutions (\cite{CaoTiti07} and Proposition~\ref{prop:rigid}).

\section{The model and the main results}\label{sec:results}

Let $M\subset\Rbb^2$ be a bounded, simply connected domain with smooth boundary, outward unit normal $\bn$,
unit tangent $\boldsymbol\tau$ and curvature $\kappa$, positive where $M$ is convex, and let
\[
\boldsymbol\tau:=(-n_2,n_1),\qquad \Omega:=M\times(-h,0).
\]
The unknowns are the horizontal velocity $\bv=(v_1,v_2)$, the temperature $T$ and the
surface elevation $\eta$.

\medskip\noindent\textbf{Notation.} For a horizontal field $\mathbf a$ on $\Omega$ let
\[
\bar{\mathbf a}:=\frac1h\int_{-h}^0\mathbf a\,\dd z,\qquad
w_{\mathbf a}(x,z):=-\int_{-h}^z\nabla\cdot\mathbf a(x,\xi)\,\dd\xi,\qquad
B(\mathbf a,\mathbf b):=(\mathbf a\cdot\nabla)\mathbf b+w_{\mathbf a}\,\partial_z\mathbf b,
\]
with the same notation $B(\mathbf a,S)$ for a scalar $S$. Norms without index are $L^2$ norms on $\Omega$ or on $M$, as
indicated by the argument. For functions on $\Omega$ and $1\le p,q\le\infty$ we use the mixed norms
\[
\nrm{\phi}_{L^q_z}(x):=\nrm{\phi(x,\cdot)}_{L^q(-h,0)},\qquad\nrm{\phi}_{L^p_xL^q_z}:=\bigl\|\nrm{\phi}_{L^q_z}\bigr\|_{L^p(M)} .
\]
The field $(\mathbf a,w_{\mathbf a})$ satisfies
\[
\nabla\cdot\mathbf a+\partial_zw_{\mathbf a}=0,\qquad w_{\mathbf a}(\cdot,-h)=0,\qquad |w_{\mathbf a}|\le\sqrt2\,\nrm{\nabla\mathbf a}_{L^1_z} .
\]
Further
\[
\nabla^\perp:=(-\partial_2,\partial_1),\qquad \curl\bv:=\partial_1v_2-\partial_2v_1,\qquad \dvg\bv:=\nabla\cdot\bv,\qquad
\bigl(\nabla\cdot(\mathbf a\otimes\mathbf b)\bigr)_j:=\partial_i(a_ib_j),
\]
with summation over repeated indices, so that $\nabla\cdot(\mathbf a\otimes\mathbf b)=(\nabla\cdot\mathbf a)\mathbf b+(\mathbf a\cdot\nabla)\mathbf b$.
The subscripts $t$ and $z$ denote partial derivatives,
\[
\bv_t:=\partial_t\bv,\qquad\bv_z:=\partial_z\bv,\qquad T_t:=\partial_tT,\qquad\eta_t:=\partial_t\eta ,
\]
and the same for the fields of the rigid-lid problem below; all other subscripts are labels.
The primitive equations with a linear free surface read
\begin{align}
&\partial_t\bv+B(\bv,\bv)+f\,\bk\times\bv+g\nabla\eta+\nabla\!\int_z^0\!T\,\dd\xi
-\nu_h\Delta\bv-\nu_z\partial_{zz}\bv=0, \label{eq:mom}\\
&\partial_t\eta+h\,\nabla\cdot\bar\bv=0, \label{eq:eta}\\
&\partial_tT+B(\bv,T)-\mu_h\Delta T-\mu_z\partial_{zz}T=Q, \label{eq:temp}
\end{align}
in $\Omega$ and $M$, with Coriolis parameter $f\in C^1(\bar M)$, gravitational acceleration $g>0$ and
positive coefficients $\nu_h,\nu_z,\mu_h,\mu_z$. The pressure $p$ is divided by the reference density $\rho_0$,
and the hydrostatic pressure $-gz$ of the state of rest is subtracted. It satisfies the hydrostatic relation
$\partial_zp=-T$ in $\Omega$. At the free surface the pressure equals the atmospheric pressure, which we here set to
zero, and $p(\cdot,\eta)=g\eta$. To leading order in $\eta$ this gives $p(\cdot,0)=g\eta$, and integration of the
hydrostatic relation yields
\[
p(x,z)=g\eta(x)+\int_z^0T(x,\xi)\,\dd\xi .
\]
Its horizontal gradient is the pressure term of \eqref{eq:mom}. The vertical velocity is $w:=w_{\bv}$. At the top it equals
$w(\cdot,0)=-h\nabla\cdot\bar\bv=\partial_t\eta$. The boundary conditions are those of Cao and
Titi~\cite{CaoTiti07} at top and bottom, and the Hodge conditions on the side walls:
\begin{equation}\label{eq:bc}
\begin{aligned}
&\partial_z\bv=0,\quad \partial_zT+\alpha T=0 &&\text{at } z=0,\\
&\partial_z\bv=0,\quad \partial_zT=0 &&\text{at } z=-h,\\
&\bv\cdot\bn=0,\quad \curl\bv=0,\quad \partial_{\bn}T=0 &&\text{on } \partial M\times(-h,0),
\end{aligned}
\end{equation}
with $\alpha>0$. The wind stress and the reference surface
temperature are also assumed to be zero.

The side-wall condition $\curl\bv=0$ is a free-slip condition. With $\bv\cdot\bn=0$, the Navier slip condition
with friction coefficient $\beta$ is equivalent to
\begin{equation*}
\curl\bv=(2\kappa-\beta)\,\bv\cdot\boldsymbol\tau\qquad\text{on }\partial M
\end{equation*}
\cite{Kelliher06}. Hence $\curl\bv=0$ is the Navier condition with $\beta=2\kappa$, and on straight walls it is the
condition of zero tangential stress. It is also the free-slip condition of the vorticity--divergence form
$\Delta\bv=\nabla\dvg\bv+\nabla^\perp\curl\bv$ of the lateral friction, which avoids the spurious drag of
piecewise-constant model coastlines~\cite{AdcroftMarshall98}. Together with $\bv\cdot\bn=0$, it is the
boundary condition of the Hodge Laplacian~\cite{Schwarz95}. The rotational part $\nabla^\perp\curl\bv$ of the viscous
term is then orthogonal to every gradient, in particular to $g\nabla\eta$.

For horizontal fields and for scalars we write
\[
A_1:=-\Delta-\partial_{zz},\qquad A:=-\nu_h\Delta-\nu_z\partial_{zz},\qquad A_T:=-\mu_h\Delta-\mu_z\partial_{zz},
\]
where $\Dom(A)$ consists of the $H^2$ fields that satisfy the velocity conditions of~\eqref{eq:bc}, and
$\Dom(A_T)$ of the functions in $H^2(\Omega)$ that satisfy the temperature conditions of~\eqref{eq:bc}. The total mass $\int_M\eta$ is
conserved, and we normalise it to zero. Throughout the paper, constants depend on $M$, $h$, the coefficients $\nu_h,\nu_z,\mu_h,\mu_z,\alpha$ and
$\nrm f_{C^1}$, and never on $g$ unless stated. Further dependencies are stated where they occur.

\begin{definition}\label{def:strong}
A triple $(\bv,T,\eta)$ is a strong solution of \eqref{eq:mom}--\eqref{eq:bc} on $[0,\tau]$ if
$\bv(t)\in\Dom(A)$ and $T(t)\in\Dom(A_T)$ for a.e.\ $t$,
\begin{gather*}
\bv,T\in L^\infty(0,\tau;H^2)\cap C([0,\tau];H^1),\qquad \partial_z\bv\in L^2(0,\tau;H^2),\\
\partial_t\bv,\partial_tT\in L^\infty(0,\tau;L^2)\cap L^2(0,\tau;H^1),
\end{gather*}
$\eta\in C([0,\tau];H^1(M))$ with $\partial_t\eta\in L^\infty(0,\tau;H^1(M))$, and the equations hold
a.e.\ in $(0,\tau)$.
\end{definition}

\begin{theorem}[Local well-posedness]\label{thm:local}
Let the heat source satisfy $Q\in C([0,\infty);L^2(\Omega))$ and $\partial_tQ\in L^2_{\mathrm{loc}}([0,\infty);L^2(\Omega))$, let
$\bv_0\in\Dom(A)$, $T_0\in\Dom(A_T)$, and let $\eta_0\in H^1(M)$ satisfy $\int_M\eta_0=0$. There is $\tau>0$,
depending on $g$, $Q$ and an upper bound for $\nrm{\bv_0}_{H^2}+\nrm{T_0}_{H^2}+\nrm{\eta_0}_{H^1}$, such that
\eqref{eq:mom}--\eqref{eq:bc} has a unique strong solution on $[0,\tau]$ with the initial data $(\bv_0,T_0,\eta_0)$.
For initial data in a bounded set of $\Dom(A)\times\Dom(A_T)\times H^1(M)$, the solution depends continuously
on the initial data in $L^2(\Omega)\times L^2(\Omega)\times L^2(M)$. If the maximal time of existence $T^\dagger$ is
finite, then
\begin{equation}\label{eq:blowup}
\limsup_{t\to T^\dagger}\bigl(\nrm{\bv(t)}_{H^2}+\nrm{T(t)}_{H^2}+\nrm{\eta(t)}_{H^1}\bigr)=\infty .
\end{equation}
\end{theorem}
\begin{proof}
The proof is given in Section~\ref{sec:local}.
\end{proof}

\begin{theorem}[Global well-posedness at small Froude number]\label{thm:froude}
There is $q_0>0$ with the following property. Let the heat source $Q=Q_\infty+Q_1$ consist of a time-independent
part $Q_\infty$ and a transient part $Q_1$ with
\begin{equation}\label{eq:Qhyp}
\begin{gathered}
Q_\infty\in L^2(\Omega)\ \text{is independent of time},\qquad\nrm{Q_\infty}\le q_0,\\
Q_1\in L^2(0,\infty;L^2(\Omega)),\qquad\partial_tQ_1\in L^1(0,\infty;L^2(\Omega))\cap L^2_{\mathrm{loc}}([0,\infty);L^2(\Omega)),
\end{gathered}
\end{equation}
in particular $Q\in C([0,\infty);L^2(\Omega))$;
let the initial velocity $\bv_0\in\Dom(A)$ have a divergence-free depth average, $\nabla\cdot\bar\bv_0=0$, let the
initial temperature be $T_0\in\Dom(A_T)$, and let the initial elevation be $\eta_0:=p_0/g$, where $p_0\in H^1(M)$ with
$\int_Mp_0=0$ is given by
\begin{equation}\label{eq:p0}
\nabla p_0=-P_\nabla\Bigl(\nabla\cdot\overline{\bv_0\otimes\bv_0}+f\,\bk\times\bar\bv_0+\nabla\overline{\textstyle\int_z^0T_0\,\dd\xi}\Bigr),
\end{equation}
and $P_\nabla$ is the $L^2(M)$-orthogonal projection onto $\{\nabla q:q\in H^1(M)\}$. There are constants $g_0$ and $K$, depending on $(\bv_0,T_0)$ and $Q$ but not on $g$, such that for
every $g\ge g_0$ the system \eqref{eq:mom}--\eqref{eq:bc} has a unique strong solution on $[0,\infty)$ with the
initial data $(\bv_0,T_0,\eta_0)$. On every bounded time interval it depends continuously on the initial data
in the sense of Theorem~\ref{thm:local}, and
\begin{equation}\label{eq:uniform}
\sup_{t\ge0}\bigl(\nrm{\bv}_{H^2}+\nrm{T}_{H^2}+g\nrm{\eta}_{H^1(M)}\bigr)\le K .
\end{equation}
\end{theorem}
\begin{proof}
The proof is given in Section~\ref{subsec:proofthm}.
\end{proof}

\begin{corollary}[Bounded time intervals]\label{cor:finite}
Let the heat source satisfy $Q\in C([0,\infty);L^2(\Omega))$ and $\partial_tQ\in L^2_{\mathrm{loc}}([0,\infty);L^2(\Omega))$, and
let $\bv_0$, $T_0$ and $\eta_0$ be as in Theorem~\ref{thm:froude}. For every $t_1>0$ there are constants $g_{t_1}$
and $K_{t_1}$, depending on $t_1$, $(\bv_0,T_0)$ and $Q$ but not on $g$, such that for every $g\ge g_{t_1}$ the
strong solution with the initial data $(\bv_0,T_0,\eta_0)$ exists on $[0,t_1]$ and satisfies \eqref{eq:uniform}
with the supremum taken over $[0,t_1]$ and with $K_{t_1}$ in place of $K$.
\end{corollary}
\begin{proof}
The proof is given in Section~\ref{subsec:proofthm}.
\end{proof}

\begin{remark}\label{rem:froude}
The data of Theorem~\ref{thm:froude} are well prepared. The depth-averaged initial velocity is divergence-free, and
\eqref{eq:eta} gives $\partial_t\eta(0)=-h\nabla\cdot\bar\bv_0=0$. With the initial elevation $\eta_0=p_0/g$ the depth-averaged
initial acceleration $\partial_t\bar\bv(0)$, computed from \eqref{eq:mom}, is orthogonal to all gradients in $L^2(M)$ and
therefore divergence-free, and the time derivative of \eqref{eq:eta} gives
\[
\partial_t\eta(0)=0,\qquad\partial_t^2\eta(0)=-h\nabla\cdot\partial_t\bar\bv(0)=0 .
\]
The initial data excite no external gravity wave of order one.
The threshold $g_0$ depends on the data and on $Q$ only through the solution $(\bu,\theta,p_s)$ of the rigid-lid
problem~\eqref{eq:rigid} with the same data, namely through $\sup_{t\ge0}(\nrm{\bu}_{H^2}+\nrm{\theta}_{H^2})$, through
$\int_0^\infty\nrm{\partial_tp_s}_{H^1(M)}\,\dd t$ and through the integrals in~\eqref{eq:integr}. The proof gives no
bound for $g_0$ in terms of the norms of the data.
\end{remark}

\section{Function spaces and inequalities}\label{sec:spaces}

The estimates of Sections~\ref{sec:local} and~\ref{sec:froude} use three groups of inequalities: identities for
fields that satisfy the side-wall conditions~\eqref{eq:bc}, elliptic estimates for $A$ and $A_T$, and anisotropic
inequalities for the vertical velocity $w_{\mathbf a}$ and the transport term $B$.

\begin{lemma}[Wall identities]\label{lem:walls}
Let $\varphi\in H^2(M)^2$ satisfy $\varphi\cdot\bn=0$ and $\curl\varphi=0$ on $\partial M$, let $\psi\in H^1(M)^2$
satisfy $\psi\cdot\bn=0$ on $\partial M$, and let $q\in H^1(M)$. Then
\begin{align}
&-\ip{\Delta\varphi}{\psi}=\ip{\curl\varphi}{\curl\psi}+\ip{\dvg\varphi}{\dvg\psi}, \label{eq:green}\\
&\ip{\nabla q}{\nabla^\perp\curl\varphi}=0, \label{eq:orth}\\
&(\partial_{\bn}\varphi)\cdot\varphi=-\kappa\,|\varphi|^2\quad\text{on }\partial M. \label{eq:curv}
\end{align}
\end{lemma}
\begin{proof}
The identity $\Delta\varphi=\nabla\dvg\varphi+\nabla^\perp\curl\varphi$ and two integrations by parts give
\[
-\ip{\Delta\varphi}{\psi}=\ip{\dvg\varphi}{\dvg\psi}+\ip{\curl\varphi}{\curl\psi}
-\int_{\partial M}\dvg\varphi\,(\psi\cdot\bn)\,\dd s-\int_{\partial M}\curl\varphi\,(\psi\cdot\boldsymbol\tau)\,\dd s,
\]
and both boundary integrals vanish. For \eqref{eq:orth} let $r:=\curl\varphi$. The identity
\[
\nabla q\cdot\nabla^\perp r=\partial_1(r\partial_2q)-\partial_2(r\partial_1q)
\]
gives
\[
\ip{\nabla q}{\nabla^\perp r}=\int_{\partial M}r\,\partial_\tau q\,\dd s=0 .
\]
For \eqref{eq:curv}, extend $\bn$ and $\boldsymbol\tau$ as constants along the normal lines and let
\[
\varphi_\tau:=\varphi\cdot\boldsymbol\tau,\qquad\varphi_n:=\varphi\cdot\bn .
\]
The Frenet formula $\partial_\tau\bn=\kappa\boldsymbol\tau$ gives
\[
\curl\varphi=\partial_{\bn}\varphi_\tau+\kappa\varphi_\tau-\partial_\tau\varphi_n\qquad\text{on }\partial M .
\]
As $\varphi_n=0$ and $\curl\varphi=0$ on $\partial M$, we obtain
\[
\partial_{\bn}\varphi_\tau=-\kappa\varphi_\tau\qquad\text{on }\partial M,
\]
and \eqref{eq:curv} follows.
\end{proof}

\begin{lemma}[Coercivity and elliptic regularity]\label{lem:elliptic}
\begin{enumerate}
\item[\textup{(a)}] For $\psi\in H^1(M)^2$ with $\psi\cdot\bn=0$ on $\partial M$,
\begin{equation}\label{eq:gaffney}
\nrm{\psi}_{H^1(M)}\le C\bigl(\nrm{\curl\psi}+\nrm{\dvg\psi}\bigr).
\end{equation}
\item[\textup{(b)}] For $\varphi\in H^2(M)^2$ with $\varphi\cdot\bn=0$ and $\curl\varphi=0$ on $\partial M$,
\begin{equation}\label{eq:hodgereg}
\nrm{\varphi}_{H^2(M)}\le C\nrm{\Delta\varphi}.
\end{equation}
\end{enumerate}
\end{lemma}
\begin{proof}
Part (a) is Gaffney's inequality together with the absence of harmonic fields with vanishing normal
component on a simply connected domain~\cite[Ch.~I, \S3]{GiraultRaviart86}, \cite[\S2.2]{Schwarz95}. Part (b)
is the elliptic regularity of the Hodge Laplacian with absolute boundary conditions~\cite[\S2.2]{Schwarz95},
whose kernel is trivial by~(a).
\end{proof}

\begin{lemma}[Elliptic estimates for $A$ and $A_T$]\label{lem:Aelliptic}
\begin{enumerate}
\item[\textup{(a)}] For $\bv\in\Dom(A)$, with $\nu_*:=\min(\nu_h,\nu_z)$,
\[
\nrm{\bv}_{H^2}\le C\nrm{A\bv},\qquad \nrm{\bv}_{H^2}\le C\nrm{A_1\bv},\qquad \ip{A\bv}{A_1\bv}\ge\nu_*\nrm{A_1\bv}^2 .
\]
The same holds for $H^2$ fields that vanish at $z=0,-h$ and satisfy the wall conditions of~\eqref{eq:bc}.
\item[\textup{(b)}] For $\bv\in\Dom(A)$ with $\nabla\cdot\bar\bv=0$ and $q\in H^1(M)$,
\[
\nrm{\bv}_{H^2}\le C\nrm{A\bv+\nabla q}.
\]
\item[\textup{(c)}] For $T\in\Dom(A_T)$,
\[
\nrm{T}_{H^2}\le C\nrm{A_TT},
\]
and for every $G\in L^2(\Omega)$ the problem $A_TT=G$ has a unique solution $T\in\Dom(A_T)$.
\end{enumerate}
\end{lemma}
\begin{proof}
Expand $\bv=\sum_{k\ge0}\bv^{(k)}(x)\cos(k\pi z/h)$ and let
\[
\ell_k:=(k\pi/h)^2,\qquad\omega_0:=h,\qquad\omega_k:=\frac h2\quad(k\ge1).
\]
Each $\bv^{(k)}$ satisfies the wall conditions, and $A$ acts on the mode $k$ as $-\nu_h\Delta+\nu_z\ell_k$. Hence
\[
\nrm{A\bv}^2=\sum_{k\ge0}\omega_k\Bigl(\nu_h^2\nrm{\Delta\bv^{(k)}}^2+2\nu_h\nu_z\ell_k\ip{-\Delta\bv^{(k)}}{\bv^{(k)}}
+\nu_z^2\ell_k^2\nrm{\bv^{(k)}}^2\Bigr).
\]
The identity \eqref{eq:green} and \eqref{eq:gaffney} give
\[
\ip{-\Delta\bv^{(k)}}{\bv^{(k)}}=\nrm{\curl\bv^{(k)}}^2+\nrm{\dvg\bv^{(k)}}^2\ge c\nrm{\nabla\bv^{(k)}}^2 .
\]
The three sums
over $k$ therefore bound $\nrm{\Delta\bv}^2$, $\nrm{\nabla\partial_z\bv}^2$ and $\nrm{\partial_{zz}\bv}^2$, and
Lemma~\ref{lem:elliptic}(b) on each mode bounds the remaining second derivatives and $\nrm{\bv}$ by $\nrm{\Delta\bv}$.
This proves the first inequality of (a), and the second is the case $\nu_h=\nu_z=1$. In
$\ip{A\bv}{A_1\bv}$ the mixed term has the coefficient $\nu_h+\nu_z\ge2\nu_*$, and the third inequality follows. The
sine expansion gives (a) for fields that vanish at the lids. For (b), the
gradient $\nabla q$ appears only in the mode $k=0$, where $\nabla\cdot\bv^{(0)}=0$ and
$\Delta\bv^{(0)}=\nabla^\perp\curl\bv^{(0)}$ is orthogonal to $\nabla q$ by \eqref{eq:orth}.

For (c), expand $T=\sum_{j\ge0}T_j(z)\phi_j(x)$ in the $L^2(M)$-normalised Neumann eigenfunctions $\phi_j$ of
$-\Delta$ on $M$, with eigenvalues $\lambda_j$. Each $T_j$ satisfies the conditions of \eqref{eq:bc} at $z=0,-h$, and
$A_T$ acts on the mode $j$ as $\mu_h\lambda_j-\mu_z\partial_{zz}$. Integration by parts in $z$ and the Robin
condition give
\[
\int_{-h}^0\lambda_jT_j\,(-\partial_{zz}T_j)\,\dd z=\lambda_j\Bigl(\int_{-h}^0|\partial_zT_j|^2\,\dd z+\alpha\,T_j(0)^2\Bigr)\ge0 .
\]
As $\nrm{\Delta T}^2=\sum_j\lambda_j^2\nrm{T_j}^2$ and $\nrm{\nabla\partial_zT}^2=\sum_j\lambda_j\nrm{\partial_zT_j}^2$, summation over $j$ yields
\[
\nrm{A_TT}^2\ge\mu_h^2\nrm{\Delta T}^2+\mu_z^2\nrm{\partial_{zz}T}^2+2\mu_h\mu_z\nrm{\nabla\partial_zT}^2 .
\]
Elliptic regularity of the Neumann problem on $M$ and the Robin condition with $\alpha>0$, see \cite[(48)]{CaoTiti07}, give
\[
\nrm{\nabla^2T}\le C\bigl(\nrm{\Delta T}+\nrm T\bigr),\qquad\ip{A_TT}{T}\ge c\nrm{T}^2 ,
\]
hence $\nrm T\le C\nrm{A_TT}$, and (c) follows. For $G\in L^2(\Omega)$, each mode of $A_TT=G$ is a
two-point problem on $(-h,0)$ with a unique solution, and the bound shows that the sum lies in $\Dom(A_T)$.
\end{proof}

\begin{lemma}[Anisotropic and trace inequalities]\label{lem:aniso}
Let $\mathbf b,\mathbf c\in H^1(\Omega)^2$, and let $\mathbf a\in H^1(\Omega)^2$ in \eqref{eq:aniso3} and
$\mathbf a\in H^2(\Omega)^2$ otherwise. Then
\begin{align}
&\nrm{\nabla\mathbf a}_{L^4_xL^1_z}^2\le C\nrm{\mathbf a}_{H^1}\nrm{\mathbf a}_{H^2},\qquad
\nrm{\mathbf b}_{L^4_xL^2_z}^2\le C\nrm{\mathbf b}\nrm{\mathbf b}_{H^1}, \label{eq:aniso1}\\
&\nrm{w_{\mathbf a}\,\mathbf b}\le C\nrm{\mathbf a}_{H^1}^{1/2}\nrm{\mathbf a}_{H^2}^{1/2}\nrm{\mathbf b}^{1/2}\nrm{\mathbf b}_{H^1}^{1/2}, \label{eq:aniso2}\\
&|\ip{w_{\mathbf a}\,\mathbf b}{\mathbf c}|\le C\nrm{\mathbf a}_{H^1}\nrm{\mathbf b}^{1/2}\nrm{\mathbf b}_{H^1}^{1/2}\nrm{\mathbf c}^{1/2}\nrm{\mathbf c}_{H^1}^{1/2}, \label{eq:aniso3}\\
&\nrm{\mathbf b(\cdot,0)}_{L^4(M)}\le C\nrm{\mathbf b}_{H^1},\qquad
\nrm{\mathbf b(\cdot,0)}_{L^{8/3}(M)}^2\le C\nrm{\mathbf b}^{1/2}\nrm{\mathbf b}_{H^1}^{3/2}. \label{eq:trace}
\end{align}
The same bounds hold for scalar $\mathbf b$ and $\mathbf c$.
\end{lemma}
\begin{proof}
As in~\cite[(41), (46)]{CaoTiti07}, Ladyzhenskaya's inequality on $M$ and the bounds
\begin{gather*}
\nrm{\phi}_{L^4(M)}^2\le C\nrm{\phi}_{L^2(M)}\nrm{\phi}_{H^1(M)},\\
\nrm{\nabla\mathbf a}_{L^2_xL^1_z}\le h^{1/2}\nrm{\nabla\mathbf a},\qquad
\bigl\|\nabla\nrm{\nabla\mathbf a}_{L^1_z}\bigr\|_{L^2(M)}\le h^{1/2}\nrm{\nabla^2\mathbf a},
\end{gather*}
applied to $\phi=\nrm{\nabla\mathbf a}_{L^1_z}$, give the first bound in~\eqref{eq:aniso1}.
Minkowski's inequality and the same inequality on each level give the second. For~\eqref{eq:aniso2} and
\eqref{eq:aniso3} we use
\begin{gather*}
\nrm{w_{\mathbf a}\mathbf b}^2\le2\int_M\nrm{\nabla\mathbf a}_{L^1_z}^2\nrm{\mathbf b}_{L^2_z}^2\,\dd x,\\
|\ip{w_{\mathbf a}\mathbf b}{\mathbf c}|\le\sqrt2\int_M\nrm{\nabla\mathbf a}_{L^1_z}\nrm{\mathbf b}_{L^2_z}\nrm{\mathbf c}_{L^2_z}\,\dd x .
\end{gather*}
H\"older's inequality on $M$, with exponents $(4,4)$ in the first case and $(2,4,4)$ in the second, and
\eqref{eq:aniso1} give both bounds. The bounds \eqref{eq:trace} follow from the trace maps
\[
H^1(\Omega)\to H^{1/2}(M)\subset L^4(M),\qquad H^{3/4}(\Omega)\to H^{1/4}(M)\subset L^{8/3}(M)
\]
and the interpolation inequality $\nrm{\mathbf b}_{H^{3/4}}\le C\nrm{\mathbf b}^{1/4}\nrm{\mathbf b}_{H^1}^{3/4}$.
\end{proof}

\begin{lemma}[Transport terms]\label{lem:transport}
Let $\mathbf b\in H^1(\Omega)^2$, $\sigma\in H^1(\Omega)$, $\bv\in H^2(\Omega)^2$ and $T\in H^2(\Omega)$, and let
\[
I:=|\ip{B(\mathbf b,\bv)}{\mathbf b}|+|\ip{B(\mathbf b,T)}{\sigma}| .
\]
\begin{enumerate}
\item[\textup{(a)}] For every $\varepsilon>0$ there is $C_\varepsilon$ with
\begin{equation}\label{eq:transA}
I\le\varepsilon\bigl(\nrm{\mathbf b}_{H^1}^2+\nrm{\sigma}_{H^1}^2\bigr)
+C_\varepsilon\bigl(\nrm{\bv}_{H^1}^2\nrm{\bv}_{H^2}^2+\nrm{T}_{H^1}^2\nrm{T}_{H^2}^2\bigr)\bigl(\nrm{\mathbf b}^2+\nrm{\sigma}^2\bigr).
\end{equation}
\item[\textup{(b)}] The same terms satisfy
\begin{equation}\label{eq:transB}
I\le C\bigl(\nrm{\bv}_{H^2}+\nrm{T}_{H^2}\bigr)\bigl(\nrm{\mathbf b}_{H^1}^2+\nrm{\sigma}_{H^1}^2\bigr).
\end{equation}
\end{enumerate}
\end{lemma}
\begin{proof}
H\"older's inequality estimates the horizontal advection, and \eqref{eq:aniso3}, with $\partial_z\bv$ and $\partial_zT$
in the place of $\mathbf b$, bounds the vertical advection:
\begin{align*}
I&\le\nrm{\nabla\bv}\nrm{\mathbf b}_{L^4}^2+\nrm{\nabla T}\nrm{\mathbf b}_{L^4}\nrm{\sigma}_{L^4}
+C\nrm{\mathbf b}_{H^1}^{3/2}\nrm{\mathbf b}^{1/2}\nrm{\partial_z\bv}^{1/2}\nrm{\partial_z\bv}_{H^1}^{1/2}\\
&\quad+C\nrm{\mathbf b}_{H^1}\nrm{\sigma}^{1/2}\nrm{\sigma}_{H^1}^{1/2}\nrm{\partial_zT}^{1/2}\nrm{\partial_zT}_{H^1}^{1/2}.
\end{align*}
For (b) we use Young's inequality and the embedding $H^1(\Omega)\subset L^4(\Omega)$,
\[
\nrm{\mathbf b}_{L^4}\le C\nrm{\mathbf b}_{H^1},\qquad\nrm{\sigma}_{L^4}\le C\nrm{\sigma}_{H^1}.
\]
For (a) we use the three-dimensional interpolation inequality and two bounds for $\bv$,
\[
\nrm{\mathbf b}_{L^4}^2\le C\nrm{\mathbf b}^{1/2}\nrm{\mathbf b}_{H^1}^{3/2},\qquad
\nrm{\nabla\bv}^2\le\nrm{\bv}_{H^1}\nrm{\bv}_{H^2},\qquad\nrm{\partial_z\bv}\nrm{\partial_z\bv}_{H^1}\le\nrm{\bv}_{H^1}\nrm{\bv}_{H^2},
\]
and the same for $\sigma$ and $T$. In each of the four products the $H^1$ norms of $\mathbf b$ and $\sigma$ appear with total power
$3/2$, and their $L^2$ norms with total power $1/2$. Young's inequality with the exponents $4/3$ and $4$ gives
\eqref{eq:transA}.
\end{proof}

\section{The free-surface system: energy and local well-posedness}\label{sec:local}

\begin{proposition}[Energy identity]\label{prop:energy}
A strong solution of \eqref{eq:mom}--\eqref{eq:bc} satisfies
\begin{multline*}
\frac12\frac{\dd}{\dd t}\Bigl(\nrm{\bv}^2+g\nrm{\eta}^2_{L^2(M)}+\nrm{T}^2\Bigr)
+\nu_h\bigl(\nrm{\curl\bv}^2+\nrm{\dvg\bv}^2\bigr)+\nu_z\nrm{\partial_z\bv}^2\\
+\mu_h\nrm{\nabla T}^2+\mu_z\nrm{\partial_zT}^2+\mu_z\alpha\nrm{T(\cdot,0)}^2_{L^2(M)}\\
=\frac h2\int_M(\nabla\cdot\bar\bv)\bigl(|\bv(\cdot,0)|^2+|T(\cdot,0)|^2\bigr)\dd x-\ip{T}{w_{\bv}}+\ip QT .
\end{multline*}
\end{proposition}
\begin{proof}
The field $(\bv,w_{\bv})$ is divergence-free in $\Omega$, $\bv\cdot\bn=0$ on the walls, and $w_{\bv}=0$ at
$z=-h$. As $w_{\bv}(\cdot,0)=-h\nabla\cdot\bar\bv$, the divergence theorem gives
\[
\ip{B(\bv,\bv)}{\bv}=\frac12\int_Mw_{\bv}(\cdot,0)\,|\bv(\cdot,0)|^2\,\dd x=-\frac h2\int_M(\nabla\cdot\bar\bv)\,|\bv(\cdot,0)|^2\,\dd x,
\]
and the same holds for $T$.
The pressure terms satisfy
\[
\ip{g\nabla\eta}{\bv}=-gh\ip{\eta}{\nabla\cdot\bar\bv}=g\ip{\eta}{\partial_t\eta},\qquad
\Bigl\langle\nabla\!\int_z^0\!T,\,\bv\Bigr\rangle=\ip{T}{w_{\bv}} .
\]
The viscous terms follow from \eqref{eq:green} and the boundary conditions~\eqref{eq:bc}.
\end{proof}

The surface integral in Proposition~\ref{prop:energy} is cubic and the energy identity gives no
bound for large data. The local theory is therefore developed in~$H^2$. Its basic quantities are the time
derivatives $\partial_t\bv$, $\partial_tT$ and $\partial_t\eta$. They satisfy the differentiated system, in which the
pressure coupling cancels against the elevation equation exactly as in Proposition~\ref{prop:energy}. Elliptic
estimates for $A$ and $A_T$ then bound the $H^2$ norms of $\bv$ and $T$ in terms of the energy of the time
derivatives and of $\partial_z\bv$ in $H^1$.

\begin{lemma}[A priori estimates in $H^2$]\label{lem:three}
Let $(\bv,T,\eta)$ be a strong solution on $[0,\tau]$, and let
\[
a:=\nrm{\bv}_{H^1}^2\nrm{\bv}_{H^2}^2+\nrm{T}_{H^1}^2\nrm{T}_{H^2}^2,\qquad
S:=\frac h2\int_M|\nabla\cdot\bar\bv|\bigl(|\bv_t(\cdot,0)|^2+|T_t(\cdot,0)|^2\bigr)\dd x ,
\]
where $S$ bounds the flux of $\frac12|\bv_t|^2$ and $\frac12|T_t|^2$ through the level $z=0$.
There are constants $c>0$, $\Lambda\ge1$ and $C$ such that, in the sense of distributions on $(0,\tau)$,
\begin{align}
&\frac{\dd}{\dd t}\bigl(\nrm{\bv_t}^2+g\nrm{\eta_t}_{L^2(M)}^2+\Lambda\nrm{T_t}^2\bigr)+c\bigl(\nrm{\bv_t}_{H^1}^2+\nrm{T_t}_{H^1}^2\bigr)\nonumber\\
&\qquad\le Ca\bigl(\nrm{\bv_t}^2+\nrm{T_t}^2\bigr)+2\Lambda S+2\Lambda|\ip{\partial_tQ}{T_t}|, \label{eq:E2}\\
&\frac{\dd}{\dd t}\ip{\bv_z}{A_1\bv_z}+c\nrm{\bv_z}_{H^2}^2\le C\bigl(1+\nrm{\bv}_{H^1}^2\bigr)\nrm{\bv}_{H^2}^2\ip{\bv_z}{A_1\bv_z}
+C\bigl(\nrm{\bv_z}^2+\nrm{T}_{H^1}^2\bigr), \label{eq:E3}
\end{align}
and, for a.e.\ $t$,
\begin{align}
&\nrm{\bv}_{H^2}\le C\bigl(\nrm{\bv_t}+\nrm{\bv}+\nrm{\bv}_{H^1}^3+\nrm{\bv}_{H^1}^2\nrm{\bv_z}_{H^1}+\nrm{T}_{H^1}+g\nrm{\nabla\eta}\bigr), \label{eq:E4}\\
&\nrm{T}_{H^2}\le C\bigl(\nrm{T_t}+\nrm{Q}+\nrm{\bv}_{H^1}\nrm{\bv}_{H^2}\nrm{T}_{H^1}\bigr). \label{eq:E4T}
\end{align}
\end{lemma}
\begin{proof}
Estimates \eqref{eq:E2} and \eqref{eq:E3} are energy estimates for the time derivatives and for $\bv_z$, and
\eqref{eq:E4}, \eqref{eq:E4T} are elliptic estimates for \eqref{eq:mom} and \eqref{eq:temp}. The time derivatives on the left of \eqref{eq:E2} and \eqref{eq:E3} exist in the sense of distributions by
the lemma of Lions and Magenes~\cite[Ch.~III, Lemma~1.2]{Temam}, because the equations for $\bv_t$ and $\bv_z$
derived below hold in $L^2(0,\tau;(H^1)')$ and $L^2(0,\tau;L^2)$, respectively.

We prove \eqref{eq:E2}. As the boundary conditions do not depend on time, $(\bv_t,T_t,\eta_t)$
satisfies
\begin{gather*}
\partial_t\bv_t+B(\bv,\bv_t)+B(\bv_t,\bv)+f\bk\times\bv_t+g\nabla\eta_t+\nabla\!\int_z^0\!T_t+A\bv_t=0,\qquad
\partial_t\eta_t+h\nabla\cdot\bar\bv_t=0,\\
\partial_tT_t+B(\bv,T_t)+B(\bv_t,T)+A_TT_t=\partial_tQ .
\end{gather*}
We take the inner products of these equations with $\bv_t$, $g\eta_t$ and $\Lambda T_t$. The Coriolis term vanishes
pointwise, the surface-pressure terms cancel, and \eqref{eq:gaffney} and the Robin condition bound the dissipation below:
\[
\ip{g\nabla\eta_t}{\bv_t}+g\ip{\partial_t\eta_t}{\eta_t}=0,\qquad\ip{A\bv_t}{\bv_t}\ge c\nrm{\bv_t}_{H^1}^2,\qquad
\ip{A_TT_t}{T_t}\ge c\nrm{T_t}_{H^1}^2 .
\]
As in Proposition~\ref{prop:energy}, the transport terms $\ip{B(\bv,\bv_t)}{\bv_t}$ and $\ip{B(\bv,T_t)}{T_t}$ are surface
integrals bounded by~$S$. The remaining transport terms are linear in $(\bv_t,T_t)$. Lemma~\ref{lem:transport}(a),
applied to $\mathbf b=\bv_t$ and $\sigma=T_t$ with $\varepsilon=c/(8\Lambda)$, and $\Lambda\ge1$ give
\[
|\ip{B(\bv_t,\bv)}{\bv_t}|+\Lambda|\ip{B(\bv_t,T)}{T_t}|\le\frac c8\bigl(\nrm{\bv_t}_{H^1}^2+\nrm{T_t}_{H^1}^2\bigr)+Ca\bigl(\nrm{\bv_t}^2+\nrm{T_t}^2\bigr).
\]
The buoyancy term satisfies
\[
|\ip{T_t}{w_{\bv_t}}|\le h\nrm{T_t}\nrm{\nabla\cdot\bv_t}\le\frac c8\nrm{\bv_t}_{H^1}^2+C\nrm{T_t}^2 ,
\]
and for $\Lambda\ge 2C/c$ the dissipation $c\Lambda\nrm{T_t}_{H^1}^2$ absorbs $C\nrm{T_t}^2$. The source contributes $2\Lambda\ip{\partial_tQ}{T_t}$. This proves~\eqref{eq:E2}.

We prove \eqref{eq:E3}. The field $\bv_z$ vanishes at $z=0,-h$ and satisfies the wall conditions. The term
$g\nabla\eta$ does not depend on $z$, and
\[
\partial_z\nabla\!\int_z^0\!T\,\dd\xi=-\nabla T,\qquad\partial_zw_{\bv}=-\nabla\cdot\bv .
\]
Differentiation of \eqref{eq:mom} in $z$ gives
\[
\partial_t\bv_z+(\bv\cdot\nabla)\bv_z+w_{\bv}\partial_z\bv_z+(\bv_z\cdot\nabla)\bv-(\nabla\cdot\bv)\bv_z
+f\bk\times\bv_z-\nabla T+A\bv_z=0 .
\]
We take the inner product with $A_1\bv_z$. The time derivative gives one half of the time derivative of
$\ip{\bv_z}{A_1\bv_z}$, and Lemma~\ref{lem:Aelliptic}(a) bounds the dissipation below:
\[
\ip{A\bv_z}{A_1\bv_z}\ge\nu_*\nrm{A_1\bv_z}^2\ge c\nrm{\bv_z}_{H^2}^2 .
\]
The three-dimensional inequalities
\begin{equation}\label{eq:sob3}
\nrm{\mathbf b}_{L^6}\le C\nrm{\mathbf b}_{H^1},\qquad
\nrm{\nabla\mathbf b}_{L^3}\le C\nrm{\mathbf b}_{H^1}^{1/2}\nrm{\mathbf b}_{H^2}^{1/2}
\end{equation}
and \eqref{eq:aniso2} give
\begin{align*}
\nrm{(\bv\cdot\nabla)\bv_z}&\le C\nrm{\bv}_{H^1}\nrm{\bv_z}_{H^1}^{1/2}\nrm{\bv_z}_{H^2}^{1/2},\\
\nrm{w_{\bv}\partial_z\bv_z}&\le C\nrm{\bv}_{H^1}^{1/2}\nrm{\bv}_{H^2}^{1/2}\nrm{\bv_z}_{H^1}^{1/2}\nrm{\bv_z}_{H^2}^{1/2},\\
\nrm{(\bv_z\cdot\nabla)\bv-(\nabla\cdot\bv)\bv_z}&\le C\nrm{\bv_z}_{H^1}\nrm{\bv}_{H^1}^{1/2}\nrm{\bv}_{H^2}^{1/2}.
\end{align*}
The Coriolis and buoyancy terms satisfy
\[
|\ip{f\bk\times\bv_z}{A_1\bv_z}|+|\ip{\nabla T}{A_1\bv_z}|\le C\bigl(\nrm{\bv_z}+\nrm{T}_{H^1}\bigr)\nrm{A_1\bv_z},
\]
and Young's inequality, $\nrm{\bv}_{H^1}\le\nrm{\bv}_{H^2}$ and $\ip{\bv_z}{A_1\bv_z}\ge c\nrm{\bv_z}_{H^1}^2$ give~\eqref{eq:E3}.

We prove \eqref{eq:E4}. Equation \eqref{eq:mom} reads $A\bv=-F$ with
\[
F:=\bv_t+B(\bv,\bv)+f\bk\times\bv+g\nabla\eta+\nabla\!\int_z^0\!T\,\dd\xi,
\]
and Lemma~\ref{lem:Aelliptic}(a) gives
\[
\nrm{\bv}_{H^2}\le C\nrm F .
\]
The advection terms satisfy
\[
\nrm{(\bv\cdot\nabla)\bv}\le C\nrm{\bv}_{H^1}^{3/2}\nrm{\bv}_{H^2}^{1/2},\qquad
\nrm{w_{\bv}\partial_z\bv}\le C\nrm{\bv}_{H^1}^{1/2}\nrm{\bv}_{H^2}^{1/2}\nrm{\bv_z}^{1/2}\nrm{\bv_z}_{H^1}^{1/2},
\]
and Young's inequality with $\nrm{\bv_z}\le\nrm{\bv}_{H^1}$ absorbs $\nrm{\bv}_{H^2}$.

We prove \eqref{eq:E4T}. The horizontal advection in $B(\bv,T)$ is estimated as in the proof of \eqref{eq:E4}, the
vertical advection with \eqref{eq:aniso2}. Lemma~\ref{lem:Aelliptic}(c) and Young's inequality give, for every
$\varepsilon>0$,
\[
\nrm{T}_{H^2}\le C\bigl(\nrm{T_t}+\nrm Q+\nrm{B(\bv,T)}\bigr),\qquad
\nrm{B(\bv,T)}\le\varepsilon\nrm{T}_{H^2}+C_\varepsilon\nrm{\bv}_{H^1}\nrm{\bv}_{H^2}\nrm{T}_{H^1},
\]
and \eqref{eq:E4T} follows for $\varepsilon$ small.
\end{proof}

\begin{remark}[The surface term]\label{rem:surface}
The surface integral in Proposition~\ref{prop:energy} is the flux of kinetic energy and of $\frac12T^2$ through the
fixed level $z=0$ with the vertical velocity
\[
w_0:=w_{\bv}(\cdot,0)=\partial_t\eta .
\]
With a nonlinear free surface
the top moves with the fluid, and this flux is absent. On the fixed domain the top conditions
\[
\nu_z\partial_z\bv=\tfrac12\,w_0\,\bv,\qquad\mu_z(\partial_zT+\alpha T)=\tfrac12\,w_0\,T\qquad\text{at }z=0
\]
differ from \eqref{eq:bc} by quadratic terms of the order neglected in the linearisation of the free surface. With
these conditions the surface integrals of the vertical viscous and diffusive terms cancel those of the advection,
and the energy identity holds without the cubic term. The second lost cancellation, the barotropic divergence
$\nabla\cdot\bar\bv$, does not depend on the top condition. 
\end{remark}

\begin{proof}[Proof of Theorem~\ref{thm:local}]
The proof constructs Galerkin approximations whose $H^2$ norms obey a polynomial differential inequality,
passes to the limit, and proves uniqueness and continuous dependence by an $L^2$ estimate for the difference
of two solutions.

\Step1 On the simply connected domain $M$ the
eigenfields of $-\Delta$ with the conditions $\varphi\cdot\bn=0$, $\curl\varphi=0$ are $\nabla\phi_j$ and
$\nabla^\perp\psi_j$, where $\phi_j$ are the Neumann and $\psi_j$ the Dirichlet eigenfunctions of $-\Delta$. They
are complete in $L^2(M)^2$ by the Helmholtz decomposition, and their products with $\cos(k\pi z/h)$ are
eigenfunctions of $A$ and $A_1$. We expand $\eta$ in the $\phi_j$ with $j\ge1$ and $T$ in eigenfunctions of
$A_T$, and truncate all expansions at the index $N$. As $\nabla\cdot\nabla\phi_j=-\lambda_j\phi_j$ and
$\nabla\cdot\nabla^\perp\psi_j=0$, the depth-averaged divergence of the velocity space lies in the elevation
space, and $g\nabla\eta$ lies in the velocity space. The Galerkin system is a system of ordinary differential
equations in which \eqref{eq:eta} holds exactly. The orthogonal projection $P_N$ onto the velocity space
commutes with $A$ and $A_1$, and $A_1(-\partial_{zz})$ maps the velocity space into itself.

\Step2 We omit the index $N$. In this step the constant $C$ may depend
also on $g$ and $\sup_{[0,1]}\nrm Q$. Lemma~\ref{lem:three} holds for the Galerkin approximations, because every multiplier
in its proof lies in the Galerkin space; the multiplier $A_1\bv_z$ corresponds to $A_1(-\partial_{zz})\bv$ in the
equation for $\bv$, and $\nrm{A\bv}=\nrm{P_NF}\le\nrm F$. We write
\[
\ip{\mathbf a}{\mathbf b}_{H^1}:=\ip{\mathbf a}{\mathbf b}+\ip{\nabla\mathbf a}{\nabla\mathbf b}+\ip{\partial_z\mathbf a}{\partial_z\mathbf b}
\]
for the inner product of $H^1(\Omega)$ and set
\begin{equation}\label{eq:Zdef}
Z:=\nrm{\bv_t}^2+g\nrm{\eta_t}^2+\Lambda\nrm{T_t}^2+\ip{\bv_z}{A_1\bv_z}+\nrm{\bv}_{H^1}^2+\nrm{T}_{H^1}^2+g\nrm{\nabla\eta}^2 .
\end{equation}
The first three terms of $Z$ form the energy of the time derivatives in \eqref{eq:E2}, the fourth is the quantity
estimated in \eqref{eq:E3}, and the last three are the $H^1$ norms of the unknowns.
As $\Lambda\ge1$, \eqref{eq:gaffney} and the lid conditions give
\[
\ip{\bv_z}{A_1\bv_z}\ge c\nrm{\bv_z}_{H^1}^2,\qquad \nrm{\bv_t}^2+\nrm{T_t}^2+\nrm{\bv_z}_{H^1}^2+\nrm{\bv}_{H^1}^2+\nrm{T}_{H^1}^2\le CZ .
\]
Every quantity on the right of \eqref{eq:E4} is bounded by a power of $Z$. In particular,
\[
g\nrm{\nabla\eta}=g^{1/2}\bigl(g\nrm{\nabla\eta}^2\bigr)^{1/2}\le g^{1/2}Z^{1/2}.
\]
Estimate \eqref{eq:E4}, and then \eqref{eq:E4T}
with the bound for $\nrm{\bv}_{H^2}$ inserted, give
\begin{equation}\label{eq:H2byZ}
\begin{aligned}
\nrm{\bv}_{H^2}&\le C\bigl(Z^{1/2}+Z^{3/2}\bigr)\le C(1+Z)^{3/2},\\
\nrm{T}_{H^2}&\le C\bigl(Z^{1/2}+1+Z^{1/2}(1+Z)^{3/2}Z^{1/2}\bigr)\le C(1+Z)^{5/2}.
\end{aligned}
\end{equation}

The surface term in \eqref{eq:E2} is estimated with \eqref{eq:trace} and Young's inequality:
\begin{align*}
S&\le C\nrm{\nabla\cdot\bar\bv}_{L^4(M)}\bigl(\nrm{\bv_t}^{1/2}\nrm{\bv_t}_{H^1}^{3/2}+\nrm{T_t}^{1/2}\nrm{T_t}_{H^1}^{3/2}\bigr)\\
&\le\frac c{4\Lambda}\bigl(\nrm{\bv_t}_{H^1}^2+\nrm{T_t}_{H^1}^2\bigr)+C\nrm{\bv}_{H^2}^4\bigl(\nrm{\bv_t}^2+\nrm{T_t}^2\bigr).
\end{align*}
The estimate \eqref{eq:H2byZ} bounds the coefficient $a$ of \eqref{eq:E2} and $\nrm{\bv}_{H^2}^4$ by $C(1+Z)^6$, and the
coefficient of \eqref{eq:E3} by $C(1+Z)^4$. Inserting these bounds and the estimate of $S$ in \eqref{eq:E2} and
\eqref{eq:E3}, we find
\begin{align*}
&\frac{\dd}{\dd t}\bigl(\nrm{\bv_t}^2+g\nrm{\eta_t}^2+\Lambda\nrm{T_t}^2\bigr)+\frac c2\bigl(\nrm{\bv_t}_{H^1}^2+\nrm{T_t}_{H^1}^2\bigr)
\le C(1+Z)^7+\Lambda\nrm{\partial_tQ}^2,\\
&\frac{\dd}{\dd t}\ip{\bv_z}{A_1\bv_z}+c\nrm{\bv_z}_{H^2}^2\le C(1+Z)^5 .
\end{align*}
The remaining terms of $Z$ satisfy
\[
\frac{\dd}{\dd t}\bigl(\nrm{\bv}_{H^1}^2+\nrm{T}_{H^1}^2\bigr)=2\ip{\bv}{\bv_t}_{H^1}+2\ip{T}{T_t}_{H^1},\qquad
\frac{\dd}{\dd t}\,g\nrm{\nabla\eta}^2=-2gh\ip{\nabla\eta}{\nabla\nabla\cdot\bar\bv},
\]
where the second identity follows from the Galerkin form of \eqref{eq:eta}. Young's inequality,
$\nrm{\nabla\nabla\cdot\bar\bv}_{L^2(M)}\le C\nrm{\bv}_{H^2}$ and \eqref{eq:H2byZ} give
\[
2\ip{\bv}{\bv_t}_{H^1}+2\ip{T}{T_t}_{H^1}-2gh\ip{\nabla\eta}{\nabla\nabla\cdot\bar\bv}
\le\frac c4\bigl(\nrm{\bv_t}_{H^1}^2+\nrm{T_t}_{H^1}^2\bigr)+C(1+Z)^2 .
\]
The sum of these inequalities is
\begin{equation}\label{eq:Zineq}
\frac{\dd Z}{\dd t}+\frac c4\bigl(\nrm{\bv_t}_{H^1}^2+\nrm{T_t}_{H^1}^2\bigr)+c\nrm{\bv_z}_{H^2}^2\le C(1+Z)^7+\Lambda\nrm{\partial_tQ}^2 .
\end{equation}

For the integration of \eqref{eq:Zineq}, let $\tau\in(0,1]$ be the largest number with
\[
6C\int_0^\tau\bigl(1+\Lambda\nrm{\partial_tQ}^2\bigr)\dd s\le\frac12\,(1+Z(0))^{-6}.
\]
Comparison with the solution of $\frac{\dd y}{\dd t}=C(1+\Lambda\nrm{\partial_tQ}^2)y^7$ gives $1+Z\le2^{1/6}(1+Z(0))$ on $[0,\tau]$, and
integration of \eqref{eq:Zineq} bounds the dissipation integral. The Galerkin projections commute with $A$ and
$A_T$ and do not increase $\nrm{\nabla\eta_0}$, and the equations at $t=0$ give $\bv_t(0)$, $T_t(0)$ and $\eta_t(0)$. With
the bilinear bound
\begin{equation}\label{eq:Badv}
\nrm{B(\mathbf a,\mathbf b)}\le C\nrm{\mathbf a}_{H^2}\nrm{\mathbf b}_{H^2},
\end{equation}
which follows from $H^2(\Omega)\subset L^\infty(\Omega)$, $H^1(\Omega)\subset L^4(\Omega)$ and \eqref{eq:aniso2}, we obtain
\[
Z(0)\le C\bigl(1+\nrm{\bv_0}_{H^2}+\nrm{T_0}_{H^2}+\nrm{\eta_0}_{H^1}\bigr)^4 .
\]
Hence $\tau$ and the bounds on $[0,\tau]$ depend only on the quantities listed in the theorem, and not on $N$.

\Step3 The bounds of Step~2 are uniform in $N$. The Aubin--Lions
lemma~\cite{Simon87} gives a subsequence converging strongly in $L^2(0,\tau;H^1)$, and the limit is a strong
solution in the sense of Definition~\ref{def:strong}. The number $\tau$ depends only on an upper bound for the data in
the norms of~\eqref{eq:blowup} and on $Q$ through quantities that are uniform for initial times in a bounded
interval. Hence a solution whose norm in~\eqref{eq:blowup} stays bounded up to $T^\dagger<\infty$
can be continued beyond~$T^\dagger$.

\Step4 Let $(\delta\bv,\delta T,\delta\eta)$ be the
difference of two strong solutions $(\bv_i,T_i,\eta_i)$, $i=1,2$, on $[0,\tau_1]$. We take the inner products of the difference equations
with $\delta\bv$, $g\delta\eta$ and $\Lambda\delta T$. The pressure coupling cancels. The transport by $\bv_1$ leaves the
surface integral
\[
\frac h2\int_M(\nabla\cdot\bar\bv_1)\bigl(|\delta\bv(\cdot,0)|^2+\Lambda|\delta T(\cdot,0)|^2\bigr)\dd x,
\]
which is estimated as $S$ in Step~2. The remaining terms are bounded as in the proof of~\eqref{eq:E2}. For
\[
Y:=\nrm{\delta\bv}^2+g\nrm{\delta\eta}^2+\Lambda\nrm{\delta T}^2
\]
we obtain
\[
\frac{\dd Y}{\dd t}\le C\bigl(1+\nrm{\bv_1}_{H^2}^4+\nrm{\bv_2}_{H^2}^4+\nrm{T_2}_{H^2}^4\bigr)Y .
\]
Gr\"onwall's inequality gives
\begin{equation}\label{eq:contdep}
Y(t)\le Y(0)\exp\Bigl(C\int_0^{\tau_1}\bigl(1+\nrm{\bv_1}_{H^2}^4+\nrm{\bv_2}_{H^2}^4+\nrm{T_2}_{H^2}^4\bigr)\dd s\Bigr).
\end{equation}
For initial data in a bounded set of $\Dom(A)\times\Dom(A_T)\times H^1(M)$ the solutions exist on a common interval
$[0,\tau]$, and Step~2 bounds their $H^2$ norms there. As $\Lambda\ge1$, \eqref{eq:contdep} proves continuous
dependence in $L^2(\Omega)\times L^2(\Omega)\times L^2(M)$. For equal data $Y(0)=0$, and the strong solution is unique.
\end{proof}

\section{Global well-posedness at small Froude number}\label{sec:froude}

The proof of Theorem~\ref{thm:froude} compares the free-surface solution with the solution of the rigid-lid problem
with the same data, and it has three parts. The rigid-lid solution exists for all times, stays bounded in $H^2$, and
its time derivatives are integrable on $(0,\infty)$ (Proposition~\ref{prop:rigid}). The difference between the two
solutions is of order $g^{-1/2}$ in $H^1$ as long as it is bounded in $H^1$ by a fixed small number
(Lemmas~\ref{lem:errL2} and~\ref{lem:errH1}). For $g\ge g_0$ a continuity argument shows that this assumption holds for all times
(Proposition~\ref{prop:compare}), and the a priori estimates of Lemma~\ref{lem:three} then give the uniform bounds
of Theorem~\ref{thm:froude}.

\subsection{The rigid-lid reference solution}\label{subsec:rigid}

The rigid-lid problem replaces $g\nabla\eta$ by the gradient of a surface pressure $p_s$ and \eqref{eq:eta} by the
constraint $\nabla\cdot\bar\bu=0$:
\begin{equation}\label{eq:rigid}
\begin{aligned}
&\partial_t\bu+B(\bu,\bu)+f\,\bk\times\bu+\nabla p_s+\nabla\!\int_z^0\!\theta\,\dd\xi+A\bu=0,\qquad
\nabla\cdot\bar\bu=0,\\
&\partial_t\theta+B(\bu,\theta)+A_T\theta=Q,
\end{aligned}
\end{equation}
with the boundary conditions~\eqref{eq:bc} and $\int_Mp_s=0$.

Global existence of the rigid-lid solution~\cite{CaoTiti07} does not suffice for the comparison. The estimates of the
difference in Sections~\ref{subsec:err}--\ref{subsec:proofthm} require
\[
\sup_{t\ge0}\bigl(\nrm{\bu}_{H^2}+\nrm{\theta}_{H^2}\bigr)<\infty,\qquad\int_0^\infty\nrm{\partial_tp_s}_{H^1(M)}\,\dd t<\infty,
\]
because $-g^{-1}\partial_tp_s$ is the source of the equation for $\zeta$, and they require that the coefficients of the
terms linear in the difference, which are built from $(\bu,\theta)$, be integrable on $(0,\infty)$. With a
time-independent heat source $Q_\infty\ne0$ the rigid-lid solution does not decay: $(\bu,\theta)$ tends to a steady
state $(\bu_\infty,\theta_\infty)$ with $\theta_\infty\ne0$, and
\[
\int_0^\infty\bigl(\nrm{\bu}_{H^1}^2\nrm{\bu}_{H^2}^2+\nrm{\theta}_{H^1}^2\nrm{\theta}_{H^2}^2\bigr)\dd t=\infty .
\]
We therefore subtract the steady state. The coefficients built from $\hat\bu:=\bu-\bu_\infty$ and
$\hat\theta:=\theta-\theta_\infty$ are integrable on $(0,\infty)$, and those built from $(\bu_\infty,\theta_\infty)$ do
not depend on time and are absorbed by the dissipation when $\nrm{Q_\infty}$ is small. The smallness of $Q_\infty$
also gives the convergence of the rigid-lid solution to the steady state. For $Q_\infty=0$ the steady state vanishes.
What is new compared with~\cite{CaoTiti07} are the side-wall conditions, the bounds uniform in time and the
integrability of the time derivatives; the estimates of~\cite{CaoTiti07} are cited and not repeated.

The number $q_0$ of Theorem~\ref{thm:froude} is fixed by finitely many smallness conditions $Cq_0\le c$, imposed in
the proofs of Propositions~\ref{prop:steady} and~\ref{prop:rigid} and of Lemma~\ref{lem:errH1}. Their constants depend
only on the quantities listed for~$C$.

\begin{proposition}[Steady state]\label{prop:steady}
Let the heat source $Q\in L^2(\Omega)$ satisfy $\nrm Q\le q_0$. The steady rigid-lid problem
\begin{equation}\label{eq:steady}
\begin{aligned}
&B(\bu_\infty,\bu_\infty)+f\,\bk\times\bu_\infty+\nabla p_\infty+\nabla\!\int_z^0\!\theta_\infty\,\dd\xi+A\bu_\infty=0,\qquad
\nabla\cdot\bar\bu_\infty=0,\\
&B(\bu_\infty,\theta_\infty)+A_T\theta_\infty=Q,
\end{aligned}
\end{equation}
with $\bu_\infty\in\Dom(A)$, $\theta_\infty\in\Dom(A_T)$, $p_\infty\in H^1(M)$ and $\int_Mp_\infty=0$, has a solution with
\begin{equation}\label{eq:steadybound}
\nrm{\bu_\infty}_{H^2}+\nrm{\theta_\infty}_{H^2}\le C\nrm Q .
\end{equation}
\end{proposition}
\begin{proof}
The steady state is the fixed point of a map built from two linear problems, and the map is a contraction on
a ball in $\Dom(A)\times\Dom(A_T)$ of radius proportional to $\nrm Q$.

\Step1 Let $P_\sigma$ be the $L^2(\Omega)$-orthogonal projection onto the closed span of the
eigenfields of Step~1 of the proof of Theorem~\ref{thm:local} with the mode $k=0$ restricted to the fields
$\nabla^\perp\psi_j$. The fields in the range of $P_\sigma$ have divergence-free depth average, the range of
$I-P_\sigma$ consists of the gradients $\nabla q$ with $q\in H^1(M)$, and $P_\sigma$ commutes with $A$. For
$\mathbf F\in L^2(\Omega)^2$ the Lax--Milgram lemma gives a unique $\bu$ in the range of $P_\sigma$ with
\[
A\bu+P_\sigma(f\bk\times\bu)=P_\sigma\mathbf F ,
\]
because
\[
\ip{A\bu}{\bu}\ge c\nrm{\bu}_{H^1}^2,\qquad\ip{f\bk\times\bu}{\bu}=0 .
\]
The inner product with $A\bu$, taken for the Galerkin approximations in the eigenfields, and Lemma~\ref{lem:Aelliptic}(a) give
\begin{equation}\label{eq:stokes}
\nrm{\bu}_{H^2}\le C\nrm{\mathbf F}.
\end{equation}
As $(I-P_\sigma)A\bu=0$, the field $(I-P_\sigma)(\mathbf F-f\bk\times\bu)$ is a gradient $\nabla p$ with $\int_Mp=0$, and
\[
A\bu+f\bk\times\bu+\nabla p=\mathbf F,\qquad\nabla\cdot\bar\bu=0 .
\]
For $G\in L^2(\Omega)$, Lemma~\ref{lem:Aelliptic}(c) gives a unique solution $\theta\in\Dom(A_T)$ of $A_T\theta=G$ with
\[
\nrm{\theta}_{H^2}\le C\nrm G .
\]

\Step2 Let $X$ be the space of pairs $(\bu,\theta)$ with $\bu\in\Dom(A)$ in the range of $P_\sigma$ and
$\theta\in\Dom(A_T)$, with the norm
\[
\nrm{(\bu,\theta)}_X:=\nrm{\bu}_{H^2}+\nrm{\theta}_{H^2}.
\]
For $(\bu,\theta)\in X$ let $\mathcal T(\bu,\theta):=(\bu^*,\theta^*)$ be the solution of
\[
A_T\theta^*=Q-B(\bu,\theta),\qquad A\bu^*+P_\sigma(f\bk\times\bu^*)=-P_\sigma\Bigl(B(\bu,\bu)+\nabla\!\int_z^0\!\theta^*\,\dd\xi\Bigr).
\]
A fixed point of $\mathcal T$, with the pressure of Step~1, solves \eqref{eq:steady}. Step~1, \eqref{eq:Badv} and
\[
\Bigl\|\nabla\!\int_z^0\!\theta^*\,\dd\xi\Bigr\|\le h\nrm{\nabla\theta^*}
\]
give
\begin{gather*}
\nrm{\mathcal T(\bu,\theta)}_X\le C_*\bigl(\nrm Q+\nrm{(\bu,\theta)}_X^2\bigr),\\
\nrm{\mathcal T(\bu_1,\theta_1)-\mathcal T(\bu_2,\theta_2)}_X\le C_*\bigl(\nrm{(\bu_1,\theta_1)}_X+\nrm{(\bu_2,\theta_2)}_X\bigr)\nrm{(\bu_1-\bu_2,\theta_1-\theta_2)}_X ,
\end{gather*}
with $C_*\ge1$ depending only on the quantities listed for~$C$. Let
\[
r:=2C_*\nrm Q,\qquad 4C_*^2q_0\le\tfrac12,\qquad\text{hence}\quad C_*r\le\tfrac14,\quad 2C_*r\le\tfrac12 .
\]
Then $\mathcal T$ maps the closed ball of radius $r$ in $X$ into itself and is a contraction there with constant
$2C_*r$. The contraction mapping theorem gives a fixed point, and
\eqref{eq:steadybound} holds with $C=2C_*$.
\end{proof}

\begin{proposition}[The rigid-lid solution]\label{prop:rigid}
Let $\bv_0\in\Dom(A)$ with $\nabla\cdot\bar\bv_0=0$, let $T_0\in\Dom(A_T)$, and let the heat source satisfy
\[
Q\in C([0,\infty);L^2(\Omega)),\qquad\partial_tQ\in L^2_{\mathrm{loc}}([0,\infty);L^2(\Omega)).
\]

\begin{enumerate}
\item[\textup{(i)}] The rigid-lid problem~\eqref{eq:rigid} has a unique global solution $(\bu,\theta,p_s)$. For every
$t_1>0$ the norms $\nrm{\bu}_{H^2}$ and $\nrm{\theta}_{H^2}$ are bounded on $[0,t_1]$, and $\bu_t,\theta_t\in L^2(0,t_1;H^1)$.
\item[\textup{(ii)}] Let $Q=Q_\infty+Q_1$ satisfy \eqref{eq:Qhyp}, and let $(\bu_\infty,\theta_\infty)$ be the steady state of
Proposition~\ref{prop:steady} for the heat source $Q_\infty$, and let
\[
\hat\bu:=\bu-\bu_\infty,\qquad\hat\theta:=\theta-\theta_\infty .
\]
There is $C_0$, depending on the data and on $Q$, such that
\begin{multline}\label{eq:integr}
\sup_{t\ge0}\bigl(\nrm{\bu}_{H^2}+\nrm{\theta}_{H^2}\bigr)
+\int_0^\infty\bigl(\nrm{\hat\bu}_{H^2}^2+\nrm{\hat\theta}_{H^2}^2\bigr)\dd t\\
+\int_0^\infty\bigl(\nrm{\bu_t}_{H^1}+\nrm{\theta_t}_{H^1}+\nrm{\bu_t}_{H^1}^2+\nrm{\theta_t}_{H^1}^2\bigr)\dd t\le C_0 .
\end{multline}

\end{enumerate}
In all cases the surface pressure satisfies
\begin{align}
&\nrm{\nabla\partial_tp_s}_{L^2(M)}\le C\bigl(\nrm{\bu_t}_{H^1}\nrm{\bu}_{H^2}+\nrm{\bu_t}+\nrm{\theta_t}_{H^1}\bigr), \label{eq:pressuret}\\
&\nrm{\nabla p_s}_{L^2(M)}\le C\bigl(\nrm{\bu}_{H^1}\nrm{\bu}_{H^2}+\nrm{\bu}+\nrm{\theta}_{H^1}\bigr). \label{eq:pressure}
\end{align}
Under (i) and (ii), respectively,
\[
\int_0^{t_1}\nrm{\partial_tp_s}_{H^1(M)}\dd t<\infty\quad(t_1>0),\qquad
\int_0^\infty\nrm{\partial_tp_s}_{H^1(M)}\dd t\le C_0 .
\]
\end{proposition}
\begin{proof}
The proof follows the a~priori chain of Cao and Titi~\cite[\S3]{CaoTiti07}, adapted to the wall
conditions~\eqref{eq:bc}, and raises the regularity to $H^2$ with Lemma~\ref{lem:three}. Under (ii) it then estimates
the difference to the steady state, first in $L^2$, then in $H^1$, then the time derivatives in
$L^1(0,\infty;H^1)$ and the $H^2$ norms.

\Step1 The proof of Theorem~\ref{thm:local} applies with $g\nabla\eta$
replaced by $\nabla p_s$ and with the velocity space restricted, in the mode $k=0$, to the fields
$\nabla^\perp\psi_j$. In the proof of \eqref{eq:E4}, Lemma~\ref{lem:Aelliptic}(b) replaces
Lemma~\ref{lem:Aelliptic}(a). The pressure term vanishes in every inner product with a field whose depth average
is divergence-free with vanishing normal component, and all surface integrals vanish because $w_{\bu}=0$ at both
lids. The solution can be continued as long as $\nrm{\bu}_{H^2}+\nrm{\theta}_{H^2}$ stays bounded.

\Step2 Let $T^\dagger$ be the maximal time of the solution of Step~1, and let $t_1\le T^\dagger$ be finite. We prove
\begin{equation}\label{eq:H1rigid}
\sup_{[0,t_1)}\bigl(\nrm{\bu}_{H^1}+\nrm{\theta}_{H^1}\bigr)+\int_0^{t_1}\bigl(\nrm{\bu}_{H^2}^2+\nrm{\theta}_{H^2}^2\bigr)\dd t<\infty .
\end{equation}
Cao and Titi prove this bound by a chain of six estimates:
\begin{enumerate}
\item[(a)] the $L^2$ estimate of $\bu$ and $\theta$~\cite[\S3.1]{CaoTiti07};
\item[(b)] the $L^6$ estimate of the baroclinic velocity $\tilde\bu:=\bu-\bar\bu$~\cite[\S3.2]{CaoTiti07};
\item[(c)] the $H^1$ estimate of the barotropic velocity $\bar\bu$~\cite[\S3.3.1]{CaoTiti07};
\item[(d)] the $L^2$ estimate of $\bu_z$~\cite[\S3.3.2]{CaoTiti07};
\item[(e)] the $H^1$ estimate of $\bu$~\cite[\S3.3.3]{CaoTiti07};
\item[(f)] the $H^1$ estimate of $\theta$~\cite[\S3.3.4]{CaoTiti07}.
\end{enumerate}
Each item is a differential inequality
\[
\frac{\dd X}{\dd t}+D\le\gamma X+\beta\quad\text{on }(0,t_1),\qquad\gamma,\beta\in L^1(0,t_1),
\]
for nonnegative functions $X$ and $D$, whose coefficients are integrable by the preceding items, and Gr\"onwall's
inequality bounds $\sup X+\int_0^{t_1}D\,\dd t$. The heat source appears through $\int_0^{t_1}\nrm Q^2\,\dd t$, and the
temperature satisfies the boundary conditions of~\cite{CaoTiti07}. The integrations by parts of the advection terms
use only $\bu\cdot\bn=0$. The side-wall condition of~\cite{CaoTiti07} is $\partial_{\bn}\bu\times\bn=0$, and our
condition $\curl\bu=0$ requires three changes of the argument.

First, the horizontal dissipation is computed with \eqref{eq:green} instead of the wall condition
of~\cite{CaoTiti07}. For the multipliers of (a), (c), (d) and (e) we obtain
\begin{gather*}
\ip{-\Delta\bu}{\bu}=\nrm{\curl\bu}^2+\nrm{\dvg\bu}^2,\qquad
\ip{\partial_t\bar\bu}{-\Delta\bar\bu}=\frac12\frac{\dd}{\dd t}\nrm{\curl\bar\bu}^2,\qquad
\ip{A\bu_z}{\bu_z}\ge c\nrm{\bu_z}_{H^1}^2,\\
\ip{\partial_t\bu+A\bu}{-\Delta\bu}=\frac12\frac{\dd}{\dd t}\bigl(\nrm{\curl\bu}^2+\nrm{\dvg\bu}^2\bigr)+\nu_h\nrm{\Delta\bu}^2
+\nu_z\bigl(\nrm{\curl\bu_z}^2+\nrm{\dvg\bu_z}^2\bigr),
\end{gather*}
and Lemma~\ref{lem:elliptic}, applied on each level, bounds the $H^1$ and $H^2$ norms of $\bu$, $\bar\bu$ and $\bu_z$ by
these quantities.

Second, the surface pressure and the gradient $\nabla\bar\Phi$ of $\bar\Phi:=\overline{\int_z^0\theta\,\dd\xi}$ appear in
(a), (c) and (e). As $\nabla\cdot\bar\bu=0$ and $\Delta\bar\bu=\nabla^\perp\curl\bar\bu$, \eqref{eq:orth} gives, for every
$q\in H^1(M)$,
\[
\ip{\nabla q}{\bu}=h\ip{\nabla q}{\bar\bu}_M=0,\qquad\ip{\nabla q}{\Delta\bu}=h\ip{\nabla q}{\Delta\bar\bu}_M=0 .
\]

Third, the inner product in (b) of the baroclinic equation with $|\tilde\bu|^4\tilde\bu$ contains a boundary
integral. Let
\[
N_6:=\nrm{\tilde\bu}_{L^6},\qquad J:=\int_\Omega|\tilde\bu|^4|\nabla\tilde\bu|^2 .
\]
The identity \eqref{eq:curv} gives
\[
\ip{-\Delta\tilde\bu}{|\tilde\bu|^4\tilde\bu}=J+\int_\Omega|\tilde\bu|^2\bigl|\nabla|\tilde\bu|^2\bigr|^2
+\int_{-h}^0\!\!\int_{\partial M}\kappa|\tilde\bu|^6\,\dd s\,\dd z ,
\]
and the boundary integral is absent under the wall condition of~\cite{CaoTiti07}. We apply the trace inequality
\[
\nrm{\phi}_{L^2(\partial M)}^2\le C\nrm{\phi}_{L^2(M)}\nrm{\phi}_{H^1(M)},\qquad\phi=|\tilde\bu|^3,\qquad
\bigl|\nabla|\tilde\bu|^3\bigr|\le3|\tilde\bu|^2|\nabla\tilde\bu|,
\]
on each level, the Cauchy--Schwarz inequality in $z$ and Young's inequality:
\[
\nu_h\Bigl|\int_{-h}^0\!\!\int_{\partial M}\kappa|\tilde\bu|^6\,\dd s\,\dd z\Bigr|\le C\bigl(N_6^6+N_6^3J^{1/2}\bigr)\le\frac{\nu_h}4J+CN_6^6 .
\]
The dissipation $\nu_hJ$ absorbs the first term, and the second adds a constant to the coefficient of $N_6^6$ in the
$L^6$ estimate of~\cite[\S3.2]{CaoTiti07}. With these three changes the chain (a)--(f) proves \eqref{eq:H1rigid}.

\Step3 Step~2 gives
\[
\int_0^{t_1}a\,\dd t<\infty,\qquad\int_0^{t_1}\bigl(1+\nrm{\bu}_{H^1}^2\bigr)\nrm{\bu}_{H^2}^2\dd t<\infty .
\]
For the rigid lid the surface term $S$ in
\eqref{eq:E2} vanishes, and the source term satisfies
\begin{equation}\label{eq:srcQ}
2\Lambda|\ip{\partial_tQ}{\theta_t}|\le\Lambda\nrm{\partial_tQ}^2+\Lambda\nrm{\theta_t}^2 .
\end{equation}
Gr\"onwall's inequality applied to \eqref{eq:E2} bounds $\nrm{\bu_t}+\nrm{\theta_t}$ on
$[0,t_1]$, and applied to \eqref{eq:E3} it bounds $\nrm{\partial_z\bu}_{H^1}$. Estimates \eqref{eq:E4}, with
Lemma~\ref{lem:Aelliptic}(b) and without the term $g\nrm{\nabla\eta}$, and \eqref{eq:E4T} then bound
$\nrm{\bu}_{H^2}+\nrm{\theta}_{H^2}$ on $[0,t_1]$. Step~1 gives a global solution. Integration of \eqref{eq:E2} bounds
$\int_0^{t_1}(\nrm{\bu_t}_{H^1}^2+\nrm{\theta_t}_{H^1}^2)\,\dd t$. This proves (i).

\Step4 From now on $Q=Q_\infty+Q_1$ satisfies \eqref{eq:Qhyp}. Let
\[
\hat\bu:=\bu-\bu_\infty,\qquad\hat\theta:=\theta-\theta_\infty,\qquad\hat p:=p_s-p_\infty .
\]
As
\[
B(\bu,\bu)-B(\bu_\infty,\bu_\infty)=B(\bu,\hat\bu)+B(\hat\bu,\bu_\infty),
\]
and similarly for the temperature, these differences satisfy the boundary conditions~\eqref{eq:bc} and
\begin{equation}\label{eq:hat}
\begin{aligned}
&\partial_t\hat\bu+B(\bu,\hat\bu)+B(\hat\bu,\bu_\infty)+f\bk\times\hat\bu+\nabla\hat p+\nabla\!\int_z^0\!\hat\theta\,\dd\xi+A\hat\bu=0,
\qquad\nabla\cdot\bar{\hat\bu}=0,\\
&\partial_t\hat\theta+B(\bu,\hat\theta)+B(\hat\bu,\theta_\infty)+A_T\hat\theta=Q_1 .
\end{aligned}
\end{equation}
We take the inner products with $\hat\bu$ and $\Lambda\hat\theta$. The pressure and Coriolis terms vanish, and
as $w_{\bu}=0$ at both lids,
\[
\ip{B(\bu,\hat\bu)}{\hat\bu}=\ip{B(\bu,\hat\theta)}{\hat\theta}=0 .
\]
Lemma~\ref{lem:transport}(b) and \eqref{eq:steadybound} give
\begin{equation}\label{eq:linsteady}
|\ip{B(\hat\bu,\bu_\infty)}{\hat\bu}|+\Lambda|\ip{B(\hat\bu,\theta_\infty)}{\hat\theta}|
\le C\Lambda\nrm{Q_\infty}\bigl(\nrm{\hat\bu}_{H^1}^2+\nrm{\hat\theta}_{H^1}^2\bigr).
\end{equation}
The buoyancy term is absorbed as in the proof of \eqref{eq:E2}, and the dissipation and the source satisfy
\[
\ip{A\hat\bu}{\hat\bu}+\Lambda\ip{A_T\hat\theta}{\hat\theta}\ge c\bigl(\nrm{\hat\bu}_{H^1}^2+\Lambda\nrm{\hat\theta}_{H^1}^2\bigr),
\qquad 2\Lambda|\ip{Q_1}{\hat\theta}|\le\frac{c\Lambda}4\nrm{\hat\theta}_{H^1}^2+C\Lambda\nrm{Q_1}^2 .
\]
For $q_0$ so small that $C\Lambda q_0\le c/8$, with the constant of \eqref{eq:linsteady}, we obtain
\begin{equation}\label{eq:L2hatdiff}
\frac{\dd}{\dd t}\bigl(\nrm{\hat\bu}^2+\Lambda\nrm{\hat\theta}^2\bigr)+c\bigl(\nrm{\hat\bu}_{H^1}^2+\nrm{\hat\theta}_{H^1}^2\bigr)\le C\nrm{Q_1}^2 .
\end{equation}
Integration gives
\begin{equation}\label{eq:L2hat}
\sup_{t\ge0}\bigl(\nrm{\hat\bu}^2+\nrm{\hat\theta}^2\bigr)+\int_0^\infty\bigl(\nrm{\hat\bu}_{H^1}^2+\nrm{\hat\theta}_{H^1}^2\bigr)\dd t
\le C\Bigl(\nrm{\hat\bu(0)}^2+\nrm{\hat\theta(0)}^2+\int_0^\infty\nrm{Q_1}^2\,\dd t\Bigr).
\end{equation}

\Step5 Let
\[
Y:=\ip{\hat\bu}{A_1\hat\bu}+\nrm{\nabla\hat\theta}^2+\nrm{\partial_z\hat\theta}^2+\alpha\nrm{\hat\theta(\cdot,0)}^2 .
\]
We take
the inner products of \eqref{eq:hat} with $A_1\hat\bu$ and $-\Delta\hat\theta-\partial_{zz}\hat\theta$. The pressure term vanishes by
\eqref{eq:orth} and because $\partial_z\hat\bu=0$ at the lids. We split $\bu=\bu_\infty+\hat\bu$ in the advection terms. The
inequalities in the proofs of \eqref{eq:E4} and \eqref{eq:E4T} give
\[
|\ip{B(\hat\bu,\hat\bu)}{A_1\hat\bu}|+|\ip{B(\hat\bu,\hat\theta)}{-\Delta\hat\theta-\partial_{zz}\hat\theta}|
\le C\bigl(\nrm{\hat\bu}_{H^1}+\nrm{\hat\theta}_{H^1}\bigr)\bigl(\nrm{\hat\bu}_{H^2}^2+\nrm{\hat\theta}_{H^2}^2\bigr).
\]
The terms with $\bu_\infty$ and $\theta_\infty$ are estimated with $H^2(\Omega)\subset L^\infty(\Omega)$,
\eqref{eq:sob3}, \eqref{eq:aniso2} and \eqref{eq:steadybound}:
\[
\nrm{B(\bu_\infty,\hat\bu)}+\nrm{B(\hat\bu,\bu_\infty)}+\nrm{B(\bu_\infty,\hat\theta)}+\nrm{B(\hat\bu,\theta_\infty)}
\le C\nrm{Q_\infty}\bigl(\nrm{\hat\bu}_{H^2}+\nrm{\hat\theta}_{H^2}\bigr).
\]
The temperature dissipation satisfies
\[
\ip{A_T\hat\theta}{-\Delta\hat\theta-\partial_{zz}\hat\theta}\ge c\nrm{\hat\theta}_{H^2}^2-C\nrm{\hat\theta}^2 .
\]
The source, the Coriolis term and the buoyancy term are bounded with Young's inequality and the interpolation inequality
\[
\nrm{\hat\theta}_{H^1}^2\le\varepsilon\nrm{\hat\theta}_{H^2}^2+C_\varepsilon\nrm{\hat\theta}^2 :
\]
\[
\begin{aligned}
|\ip{Q_1}{-\Delta\hat\theta-\partial_{zz}\hat\theta}|&\le\frac{c_1}4\nrm{\hat\theta}_{H^2}^2+C\nrm{Q_1}^2,\\
|\ip{f\bk\times\hat\bu}{A_1\hat\bu}|&\le\frac{c_1}4\nrm{\hat\bu}_{H^2}^2+C\nrm{\hat\bu}^2,\\
\Bigl|\Bigl\langle\nabla\!\int_z^0\!\hat\theta\,\dd\xi,A_1\hat\bu\Bigr\rangle\Bigr|&\le\frac{c_1}4\bigl(\nrm{\hat\bu}_{H^2}^2+\nrm{\hat\theta}_{H^2}^2\bigr)+C\nrm{\hat\theta}^2 .
\end{aligned}
\]
For $Cq_0\le c_1/4$ we obtain
\begin{equation}\label{eq:Ydecay}
\frac{\dd Y}{\dd t}+c_1\bigl(\nrm{\hat\bu}_{H^2}^2+\nrm{\hat\theta}_{H^2}^2\bigr)
\le C_1Y^{1/2}\bigl(\nrm{\hat\bu}_{H^2}^2+\nrm{\hat\theta}_{H^2}^2\bigr)+C_2\bigl(\nrm{\hat\bu}^2+\nrm{\hat\theta}^2+\nrm{Q_1}^2\bigr)
\end{equation}
with constants $c_1,C_1,C_2$ depending only on the quantities listed for~$C$. Let
\[
\delta:=\frac{c_1}{4C_1},\qquad c\bigl(\nrm{\hat\bu}_{H^1}^2+\nrm{\hat\theta}_{H^1}^2\bigr)\le Y\le C\bigl(\nrm{\hat\bu}_{H^1}^2+\nrm{\hat\theta}_{H^1}^2\bigr),
\]
where the lower bound follows from \eqref{eq:gaffney} and \cite[(48)]{CaoTiti07} and is used in the first term on the right of
\eqref{eq:Ydecay}. The bound \eqref{eq:L2hat} shows that $Y$ and the last term of \eqref{eq:Ydecay} are integrable on $(0,\infty)$, and there is $t_2$ with
\[
Y(t_2)\le\delta^2,\qquad C_2\int_{t_2}^\infty\bigl(\nrm{\hat\bu}^2+\nrm{\hat\theta}^2+\nrm{Q_1}^2\bigr)\dd t\le\delta^2 .
\]
On every interval $[t_2,t]$ on which $Y\le4\delta^2$, the first term on the right of \eqref{eq:Ydecay} satisfies
\[
C_1Y^{1/2}\bigl(\nrm{\hat\bu}_{H^2}^2+\nrm{\hat\theta}_{H^2}^2\bigr)\le\frac{c_1}2\bigl(\nrm{\hat\bu}_{H^2}^2+\nrm{\hat\theta}_{H^2}^2\bigr),
\]
and integration gives $Y(t)\le Y(t_2)+\delta^2\le2\delta^2$. Continuity of $Y$
gives $Y\le2\delta^2$ for all $t\ge t_2$, and
\begin{equation}\label{eq:Yafter}
\frac{\dd Y}{\dd t}+\frac{c_1}2\bigl(\nrm{\hat\bu}_{H^2}^2+\nrm{\hat\theta}_{H^2}^2\bigr)\le C_2\bigl(\nrm{\hat\bu}^2+\nrm{\hat\theta}^2+\nrm{Q_1}^2\bigr)\qquad(t\ge t_2).
\end{equation}
Integration of \eqref{eq:Yafter} and (i) on $[0,t_2]$ give
\[
\sup_{t\ge0}Y+\int_0^\infty\bigl(\nrm{\hat\bu}_{H^2}^2+\nrm{\hat\theta}_{H^2}^2\bigr)\dd t<\infty .
\]
Moreover $Y(t)\to0$ as $t\to\infty$: with
\[
f(r):=C_2\int_r^\infty\bigl(\nrm{\hat\bu}^2+\nrm{\hat\theta}^2+\nrm{Q_1}^2\bigr)\dd s,
\]
for $t\ge t_2+1$ and $s\in[t-1,t]$, \eqref{eq:Yafter} and averaging in $s$ give
\[
Y(t)\le Y(s)+f(t-1),\qquad Y(t)\le\int_{t-1}^tY\,\dd s+f(t-1),
\]
and the right side tends to zero. In particular,
\[
\hat a:=\nrm{\hat\bu}_{H^1}^2\nrm{\hat\bu}_{H^2}^2+\nrm{\hat\theta}_{H^1}^2\nrm{\hat\theta}_{H^2}^2
\qquad\text{satisfies}\qquad\int_0^\infty\hat a\,\dd t<\infty .
\]

\Step6 The pair $(\bu_t,\theta_t)$ satisfies the time
derivative of \eqref{eq:rigid}, whose temperature equation has the right side $\partial_tQ_1$. We take the inner
products with $\bu_t$ and $\Lambda\theta_t$. The pressure and Coriolis terms vanish,
\[
\ip{B(\bu,\bu_t)}{\bu_t}=\ip{B(\bu,\theta_t)}{\theta_t}=0,
\]
and the buoyancy term is absorbed as in the proof of \eqref{eq:E2}. In the terms $B(\bu_t,\bu)$ and $B(\bu_t,\theta)$ we
split $\bu=\bu_\infty+\hat\bu$ and $\theta=\theta_\infty+\hat\theta$. The parts with $\hat\bu$ and $\hat\theta$ are estimated by
Lemma~\ref{lem:transport}(a), applied to $\mathbf b=\bu_t$ and $\sigma=\theta_t$ with the coefficients $\hat\bu$ and $\hat\theta$.
The parts with $\bu_\infty$ and $\theta_\infty$ are estimated by Lemma~\ref{lem:transport}(b) and \eqref{eq:steadybound}.
For $q_0$ as small as in Step~4 they are bounded by $\frac c8(\nrm{\bu_t}_{H^1}^2+\nrm{\theta_t}_{H^1}^2)$. Let
\[
W:=\nrm{\bu_t}^2+\Lambda\nrm{\theta_t}^2,\qquad D_1:=\nrm{\bu_t}_{H^1}^2+\nrm{\theta_t}_{H^1}^2 .
\]
With $\nrm{\theta_t}\le(W/\Lambda)^{1/2}$ we obtain
\[
\frac{\dd W}{\dd t}+cD_1\le C\hat aW+2\Lambda^{1/2}\nrm{\partial_tQ_1}\,W^{1/2}.
\]
As $W\le\Lambda D_1$, the left side is bounded below:
\[
\frac{\dd W}{\dd t}+cD_1\ge\frac{\dd W}{\dd t}+\frac c2D_1+2\varrho W,\qquad\varrho:=\frac c{4\Lambda}.
\]
For $\varepsilon>0$ let $y:=(W+\varepsilon)^{1/2}$. Then
\[
\frac{\dd y}{\dd t}=\frac1{2y}\frac{\dd W}{\dd t},\qquad\frac{W}y\ge y-\varepsilon^{1/2},\qquad W^{1/2}\le y ,
\]
and division by $2y$ gives
\begin{equation}\label{eq:ylin}
\frac{\dd y}{\dd t}+\varrho y+\frac c4\,\frac{D_1}y\le C\hat a\,y+\Lambda^{1/2}\nrm{\partial_tQ_1}+\varrho\varepsilon^{1/2}.
\end{equation}
Let $t_1>0$ and
\[
m:=\exp\Bigl(C\int_0^\infty\hat a\,\dd t\Bigr),\qquad\mathcal F:=\int_0^\infty\nrm{\partial_tQ_1}\,\dd t .
\]
Gr\"onwall's inequality applied to \eqref{eq:ylin} on $[0,t_1]$ gives
\[
y(t)\le m\Bigl(y(0)e^{-\varrho t}+\int_0^te^{-\varrho(t-s)}\bigl(\Lambda^{1/2}\nrm{\partial_tQ_1(s)}+\varrho\varepsilon^{1/2}\bigr)\dd s\Bigr).
\]
Hence, with $y(0)=(W(0)+\varepsilon)^{1/2}$,
\begin{equation}\label{eq:ybound}
\sup_{[0,t_1]}y\le m\bigl(y(0)+\Lambda^{1/2}\mathcal F+\varepsilon^{1/2}\bigr)=:M_\varepsilon,\qquad
\int_0^{t_1}y\,\dd t\le m\Bigl(\frac{y(0)+\Lambda^{1/2}\mathcal F}{\varrho}+\varepsilon^{1/2}t_1\Bigr).
\end{equation}
Integration of \eqref{eq:ylin} over $(0,t_1)$ and \eqref{eq:ybound} give
\[
\frac c4\int_0^{t_1}\frac{D_1}y\,\dd t\le y(0)+CM_\varepsilon\int_0^\infty\hat a\,\dd t+\Lambda^{1/2}\mathcal F+\varrho\varepsilon^{1/2}t_1 .
\]
The Cauchy--Schwarz inequality yields
\[
\int_0^{t_1}D_1^{1/2}\,\dd t\le\Bigl(\int_0^{t_1}\frac{D_1}y\,\dd t\Bigr)^{1/2}\Bigl(\int_0^{t_1}y\,\dd t\Bigr)^{1/2}.
\]
We let $\varepsilon\to0$. The right side is then bounded independently of $t_1$, and $t_1\to\infty$ gives
\[
\int_0^\infty\bigl(\nrm{\bu_t}_{H^1}+\nrm{\theta_t}_{H^1}\bigr)\dd t\le\sqrt2\int_0^\infty D_1^{1/2}\,\dd t<\infty .
\]
The bound \eqref{eq:ybound} with $\varepsilon\to0$ bounds $\sup_tW$, and integration of the inequality for $W$ bounds
$\int_0^\infty D_1\,\dd t$.

\Step7 Lemma~\ref{lem:Aelliptic}(b), applied to the first equation of \eqref{eq:hat}, and the estimates of Step~5 give
\begin{equation}\label{eq:uhatH2}
\nrm{\hat\bu}_{H^2}\le C\bigl(\nrm{\bu_t}+\nrm{\hat\bu}+\nrm{\hat\theta}_{H^1}\bigr)+C\bigl(\nrm{\hat\bu}_{H^1}+\nrm{Q_\infty}\bigr)\nrm{\hat\bu}_{H^2}.
\end{equation}
As $Y(t)\to0$, there is $t_3$ such that $C\nrm{\hat\bu(t)}_{H^1}\le\frac14$ for $t\ge t_3$, with the constant $C$
of \eqref{eq:uhatH2}. We also require $Cq_0\le\frac14$. For $t\ge t_3$ we obtain
\[
\nrm{\hat\bu}_{H^2}\le2C\bigl(\nrm{\bu_t}+\nrm{\hat\bu}+\nrm{\hat\theta}_{H^1}\bigr),
\]
which is bounded by Steps~4--6. Hence $\nrm{\bu}_{H^2}$ is bounded on $[t_3,\infty)$. For the temperature we use
$H^2(\Omega)\subset L^\infty(\Omega)$ for the horizontal advection and \eqref{eq:aniso2} for the vertical advection:
\[
\nrm{B(\bu,\hat\theta)}\le C\nrm{\bu}_{H^2}\nrm{\hat\theta}_{H^1}+C\nrm{\bu}_{H^2}\nrm{\hat\theta}_{H^1}^{1/2}\nrm{\hat\theta}_{H^2}^{1/2}.
\]
Lemma~\ref{lem:Aelliptic}(c), applied to the second equation of \eqref{eq:hat}, this bound, the bound for
$B(\hat\bu,\theta_\infty)$ in Step~5 and Young's inequality give
\[
\nrm{\hat\theta}_{H^2}\le C\Bigl(\nrm{\theta_t}+\nrm{Q_1}+\nrm{\hat\theta}+\bigl(1+\nrm{\bu}_{H^2}^2\bigr)\nrm{\hat\theta}_{H^1}+\nrm{Q_\infty}\nrm{\hat\bu}_{H^2}\Bigr).
\]
For $t\ge1$ the fundamental theorem of calculus, applied on $[s,t]$ with $s\in[t-1,t]$, and averaging in $s$ give
\[
\nrm{Q_1(t)}\le\Bigl(\int_{t-1}^t\nrm{Q_1}^2\,\dd s\Bigr)^{1/2}+\int_0^\infty\nrm{\partial_tQ_1}\,\dd s .
\]
The right side of the bound for $\nrm{\hat\theta}_{H^2}$ is therefore bounded on $[t_3,\infty)$. On $[0,t_3]$ the norms are
bounded by (i). Together with \eqref{eq:steadybound} and Steps~5 and~6, this proves \eqref{eq:integr}.

\Step8 As $w_{\bu}=0$ at both lids, the depth average of $B(\bu,\bu)$ equals
$\nabla\cdot\overline{\bu\otimes\bu}$. Let $P_\nabla$ be the projection of Section~\ref{sec:results}. The field
$\partial_t\bar\bu$ is divergence-free with vanishing normal component, and $\Delta\bar\bu=\nabla^\perp\curl\bar\bu$ is
orthogonal to gradients by \eqref{eq:orth}. The depth average of \eqref{eq:rigid} gives
\[
\nabla p_s=-P_\nabla\Bigl(\nabla\cdot\overline{\bu\otimes\bu}+f\bk\times\bar\bu+\nabla\overline{\textstyle\int_z^0\theta}\Bigr).
\]
Part (i) and interpolation give $\bu,\theta\in C([0,\infty);H^{7/4}(\Omega))$, and $H^{7/4}(\Omega)$ is an algebra; hence both
sides are continuous in time with values in $L^2(M)$. At $t=0$ the right side coincides with that of
\eqref{eq:p0}, and $p_s(0)=p_0$.
The embeddings of $H^2(\Omega)$ in $L^\infty(\Omega)$ and of $H^1(\Omega)$ in $L^4(\Omega)$ give
\[
\nrm{\nabla\cdot(\bu_t\otimes\bu+\bu\otimes\bu_t)}\le C\nrm{\bu_t}_{H^1}\nrm{\bu}_{H^2},
\]
and differentiation in time
gives \eqref{eq:pressuret}. The estimate \eqref{eq:pressure} follows in the same way. The integral bounds follow
from \eqref{eq:pressuret}, the Cauchy--Schwarz inequality and the Poincar\'e inequality for $\partial_tp_s$, which has
mean zero: under (i) with the bounds of (i), and under (ii) with \eqref{eq:integr}, which gives
\[
\int_0^\infty\nrm{\partial_tp_s}_{H^1(M)}\dd t\le C\Bigl(1+\sup_{t\ge0}\nrm{\bu}_{H^2}\Bigr)\int_0^\infty\bigl(\nrm{\bu_t}_{H^1}+\nrm{\theta_t}_{H^1}\bigr)\dd t\le C_0 .
\]

\end{proof}

\subsection{The equations for the difference}\label{subsec:err}

Let $(\bv,T,\eta)$ be the free-surface solution of Theorem~\ref{thm:local} with the data of
Theorem~\ref{thm:froude}, defined on $[0,T^\dagger)$, and define the differences
\[
\be:=\bv-\bu,\qquad \vartheta:=T-\theta,\qquad \zeta:=\eta-\frac{p_s}{g}.
\]
At $t=0$ all three vanish, because $p_s(0)=p_0$ by Step~8 of the proof of Proposition~\ref{prop:rigid}. As
$\nabla\cdot\bar\bu=0$ and $B$ is bilinear, they satisfy
\begin{equation}\label{eq:err}
\begin{aligned}
&\partial_t\be+B(\bu,\be)+B(\be,\bu)+B(\be,\be)+f\bk\times\be+g\nabla\zeta+\nabla\!\int_z^0\!\vartheta+A\be=0,\\
&\partial_t\zeta+h\nabla\cdot\bar\be=-\frac1g\,\partial_tp_s,\\
&\partial_t\vartheta+B(\bu,\vartheta)+B(\be,\theta)+B(\be,\vartheta)+A_T\vartheta=0 .
\end{aligned}
\end{equation}
The source $-g^{-1}\partial_tp_s$ is the only term that does not vanish with the differences. The estimates below
hold on every interval $[0,t^*]\subset[0,T^\dagger)$ on which
\begin{equation}\label{eq:boot}
\nrm{\be(t)}_{H^1}+\nrm{\vartheta(t)}_{H^1}\le\delta_0 .
\end{equation}
The number $\delta_0\in(0,1]$ is fixed by finitely many smallness conditions $C\delta_0\le c$, imposed in the proofs of
Lemmas~\ref{lem:errL2} and~\ref{lem:errH1} and of Proposition~\ref{prop:compare}. Their constants depend only on the
quantities listed for~$C$, and $\delta_0$ depends neither on $g$ nor on the data.
Lemmas~\ref{lem:errL2} and~\ref{lem:errH1} estimate the difference under the assumption~\eqref{eq:boot}, and
Proposition~\ref{prop:compare} shows that \eqref{eq:boot} holds for all times when $g$ is large. In both lemmas the
pressure coupling $g\nabla\zeta$ cancels against the equation for $\zeta$, and the source $-g^{-1}\partial_tp_s$ gives
the factor $1/g$ in the estimates.

\subsection{The difference in $L^2$}

\begin{lemma}[The difference in $L^2$]\label{lem:errL2}
Under \eqref{eq:boot}, the energy of the difference,
\[
X_0:=\nrm{\be}^2+g\nrm{\zeta}^2_{L^2(M)}+\Lambda\nrm{\vartheta}^2,
\]
satisfies
\[
\sup_{[0,t^*]}X_0+\int_0^{t^*}\bigl(\nrm{\be}_{H^1}^2+\nrm{\vartheta}_{H^1}^2\bigr)\dd t\le\frac{K_0}g,
\]
with $K_0$ depending on the data through the rigid-lid solution and not on $g$ or $t^*$.
\end{lemma}
\begin{proof}
The proof is an energy estimate for \eqref{eq:err}. After the cancellation of the pressure coupling, the terms
without sign are linear in the difference, cubic surface integrals, or the source. We take the inner products of \eqref{eq:err} with $\be$, $g\zeta$ and $\Lambda\vartheta$. The pressure coupling cancels,
and the Coriolis term vanishes. As $(\bu,w_{\bu})$ is divergence-free with $w_{\bu}=0$ at both lids, the transport by
$\bu$ gives no contribution:
\[
\ip{g\nabla\zeta}{\be}+gh\ip{\nabla\cdot\bar\be}{\zeta}=0,\qquad\ip{B(\bu,\be)}{\be}=\ip{B(\bu,\vartheta)}{\vartheta}=0 .
\]
With \eqref{eq:gaffney} and the Robin condition, the dissipation and the buoyancy term satisfy
\[
\ip{A\be}{\be}+\Lambda\ip{A_T\vartheta}{\vartheta}\ge c\bigl(\nrm{\be}_{H^1}^2+\Lambda\nrm{\vartheta}_{H^1}^2\bigr),\qquad
|\ip{\vartheta}{w_{\be}}|\le h\nrm{\vartheta}\nrm{\nabla\cdot\be},
\]
and the buoyancy term is absorbed as in the proof of~\eqref{eq:E2}.

In the terms linear in the difference we split $\bu=\bu_\infty+\hat\bu$ and $\theta=\theta_\infty+\hat\theta$. The parts
with $\hat\bu$ and $\hat\theta$ are estimated by Lemma~\ref{lem:transport}(a), applied to $\mathbf b=\be$ and
$\sigma=\vartheta$ with the coefficients $\hat\bu$, $\hat\theta$ and with $\varepsilon=c/(16\Lambda)$. The parts with
$\bu_\infty$ and $\theta_\infty$ are estimated by Lemma~\ref{lem:transport}(b) and \eqref{eq:steadybound}, and for $q_0$
as small as in Step~4 of the proof of Proposition~\ref{prop:rigid} they are absorbed by the dissipation. With
\[
a_0:=C\bigl(\nrm{\hat\bu}_{H^1}^2\nrm{\hat\bu}_{H^2}^2+\nrm{\hat\theta}_{H^1}^2\nrm{\hat\theta}_{H^2}^2\bigr)
\]
we obtain
\[
|\ip{B(\be,\bu)}{\be}|+\Lambda|\ip{B(\be,\theta)}{\vartheta}|\le\frac c4\bigl(\nrm{\be}_{H^1}^2+\Lambda\nrm{\vartheta}_{H^1}^2\bigr)+a_0X_0 .
\]
The field $(\be,w_{\be})$ is divergence-free with $\be\cdot\bn=0$ and $w_{\be}(\cdot,-h)=0$. Hence the cubic terms
are surface integrals,
\[
\ip{B(\be,\be)}{\be}+\Lambda\ip{B(\be,\vartheta)}{\vartheta}=-\frac h2\int_M(\nabla\cdot\bar\be)\bigl(|\be(\cdot,0)|^2+\Lambda|\vartheta(\cdot,0)|^2\bigr)\dd x,
\]
and \eqref{eq:trace} and \eqref{eq:boot} give
\[
\frac h2\Bigl|\int_M(\nabla\cdot\bar\be)\bigl(|\be(\cdot,0)|^2+\Lambda|\vartheta(\cdot,0)|^2\bigr)\dd x\Bigr|
\le C\nrm{\be}_{H^1}\bigl(\nrm{\be}_{H^1}^2+\nrm{\vartheta}_{H^1}^2\bigr)\le C\delta_0\bigl(\nrm{\be}_{H^1}^2+\nrm{\vartheta}_{H^1}^2\bigr).
\]
We require $C\delta_0\le c/8$. The source
satisfies
\[
|\ip{\partial_tp_s}{\zeta}|\le g^{-1/2}\nrm{\partial_tp_s}\bigl(g\nrm{\zeta}^2\bigr)^{1/2}\le g^{-1/2}\nrm{\partial_tp_s}X_0^{1/2}.
\]
These estimates give
\begin{equation}\label{eq:X0}
\frac{\dd X_0}{\dd t}+c\bigl(\nrm{\be}_{H^1}^2+\nrm{\vartheta}_{H^1}^2\bigr)\le2a_0X_0+2g^{-1/2}\nrm{\partial_tp_s}X_0^{1/2},
\end{equation}
and $\int_0^\infty a_0\,\dd t<\infty$ by Proposition~\ref{prop:rigid}. Young's inequality gives
\[
2g^{-1/2}\nrm{\partial_tp_s}X_0^{1/2}\le\nrm{\partial_tp_s}X_0+\frac1g\nrm{\partial_tp_s},
\]
and Gr\"onwall's inequality with $X_0(0)=0$ yields
\[
X_0(t)\le\frac1g\int_0^\infty\nrm{\partial_tp_s}\,\dd s\,\exp\Bigl(\int_0^\infty\bigl(2a_0+\nrm{\partial_tp_s}\bigr)\dd s\Bigr).
\]
Integration of \eqref{eq:X0} bounds the dissipation integral:
\[
c\int_0^{t^*}\bigl(\nrm{\be}_{H^1}^2+\nrm{\vartheta}_{H^1}^2\bigr)\dd t\le2\sup X_0\int_0^\infty a_0\,\dd t
+2g^{-1/2}\bigl(\sup X_0\bigr)^{1/2}\int_0^\infty\nrm{\partial_tp_s}\,\dd t\le\frac Cg .
\]
\end{proof}

\subsection{The difference in $H^1$}\label{subsec:errH1}

\begin{lemma}[The difference in $H^1$]\label{lem:errH1}
Under \eqref{eq:boot},
\[
X_1:=\ip{\be}{A_1\be}+g\nrm{\nabla\zeta}^2_{L^2(M)}+\Lambda\bigl(\nrm{\nabla\vartheta}^2+\nrm{\partial_z\vartheta}^2+\alpha\nrm{\vartheta(\cdot,0)}^2\bigr)
\]
satisfies
\[
c\bigl(\nrm{\be}_{H^1}^2+\nrm{\vartheta}_{H^1}^2+g\nrm{\nabla\zeta}^2\bigr)\le X_1\le C\bigl(\nrm{\be}_{H^1}^2+\nrm{\vartheta}_{H^1}^2+g\nrm{\nabla\zeta}^2\bigr)
\]
and
\[
\sup_{[0,t^*]}X_1+\int_0^{t^*}\bigl(\nrm{\be}_{H^2}^2+\nrm{\vartheta}_{H^2}^2\bigr)\dd t\le\frac{K_1}g,
\]
with $K_1$ depending on the data through the rigid-lid solution and not on $g$ or $t^*$.
\end{lemma}
\begin{proof}
We take the inner product of the first equation of \eqref{eq:err} with $A_1\be$, of the gradient of the
second with $g\nabla\zeta$, and of the third with $\Lambda(-\Delta\vartheta-\partial_{zz}\vartheta)$. The surface pressure cancels
exactly. The remaining terms are linear in the difference, quadratic and absorbed under~\eqref{eq:boot}, or of
order $1/g$.

The vertical part of $A_1\be$ gives no contribution, because $\nabla\zeta$ does not depend on $z$ and
$\partial_z\be=0$ at the lids. The decomposition $\Delta\bar\be=\nabla\nabla\cdot\bar\be+\nabla^\perp\curl\bar\be$ and
\eqref{eq:orth}, applicable because $\curl\bar\be=0$ on $\partial M$, give
\[
\ip{g\nabla\zeta}{A_1\be}=g\ip{\nabla\zeta}{-\Delta\be}+g\ip{\nabla\zeta}{-\partial_{zz}\be}
=gh\ip{\nabla\zeta}{-\Delta\bar\be}_M=-gh\ip{\nabla\zeta}{\nabla\nabla\cdot\bar\be}_M .
\]
The gradient of the second equation of \eqref{eq:err} gives
\[
\frac g2\frac{\dd}{\dd t}\nrm{\nabla\zeta}^2=-gh\ip{\nabla\nabla\cdot\bar\be}{\nabla\zeta}-\ip{\nabla\partial_tp_s}{\nabla\zeta},
\]
and the two terms with the factor $gh$ cancel in the sum. For the temperature, the Neumann condition on the walls and
the conditions at the lids give, as in~\cite[\S3.3.4]{CaoTiti07},
\[
\ip{\partial_t\vartheta}{-\Delta\vartheta-\partial_{zz}\vartheta}=\frac12\frac{\dd}{\dd t}\bigl(\nrm{\nabla\vartheta}^2+\nrm{\partial_z\vartheta}^2+\alpha\nrm{\vartheta(\cdot,0)}^2\bigr),
\]
and elliptic regularity of the Neumann problem on each level gives the lower bound
\[
\Lambda\ip{A_T\vartheta}{-\Delta\vartheta-\partial_{zz}\vartheta}\ge c\Lambda\nrm{\vartheta}_{H^2}^2-C\Lambda\nrm{\vartheta}^2 .
\]
With
\eqref{eq:green} and Lemma~\ref{lem:Aelliptic}(a) we obtain
\begin{equation}\label{eq:X1a}
\frac12\frac{\dd X_1}{\dd t}+\nu_*\nrm{A_1\be}^2+c\Lambda\nrm{\vartheta}_{H^2}^2\le
-\ip{\nabla\partial_tp_s}{\nabla\zeta}+C\nrm{\vartheta}^2+R_{\mathrm{lin}}+R_{\mathrm{quad}},
\end{equation}
where $R_{\mathrm{lin}}$ and $R_{\mathrm{quad}}$ are the inner products of the linear and the quadratic terms of
\eqref{eq:err} with the multipliers, and Lemma~\ref{lem:Aelliptic}(a) gives
\[
\nrm{\be}_{H^2}\le C\nrm{A_1\be}.
\]

The linear terms are estimated with $H^2(\Omega)\subset L^\infty(\Omega)$, \eqref{eq:sob3} and \eqref{eq:aniso2}:
\[
\begin{aligned}
\nrm{B(\bu,\be)}+\nrm{B(\be,\bu)}&\le C\bigl(\nrm{\bu_\infty}_{H^2}+\nrm{\hat\bu}_{H^2}\bigr)\bigl(\nrm{\be}_{H^1}+\nrm{\be}_{H^1}^{1/2}\nrm{\be}_{H^2}^{1/2}\bigr),\\
\nrm{B(\bu,\vartheta)}&\le C\bigl(\nrm{\bu_\infty}_{H^2}+\nrm{\hat\bu}_{H^2}\bigr)\bigl(\nrm{\vartheta}_{H^1}+\nrm{\vartheta}_{H^1}^{1/2}\nrm{\vartheta}_{H^2}^{1/2}\bigr),\\
\nrm{B(\be,\theta)}&\le C\bigl(\nrm{\theta_\infty}_{H^2}+\nrm{\hat\theta}_{H^2}\bigr)\bigl(\nrm{\be}_{H^1}+\nrm{\be}_{H^1}^{1/2}\nrm{\be}_{H^2}^{1/2}\bigr).
\end{aligned}
\]
The parts with $\bu_\infty,\theta_\infty$, the Coriolis term and the buoyancy term contribute to $|R_{\mathrm{lin}}|$
at most
\[
C\nrm{Q_\infty}\bigl(\nrm{\be}_{H^2}+\nrm{\vartheta}_{H^2}\bigr)^2+C\nrm{\be}\nrm{A_1\be}+C\nrm{\vartheta}_{H^1}\nrm{A_1\be},
\]
by \eqref{eq:steadybound}. We require $Cq_0\le\frac18\min(\nu_*,c\Lambda)$. Young's inequality gives
\[
|R_{\mathrm{lin}}|\le\frac{\nu_*}4\nrm{A_1\be}^2+\frac{c\Lambda}4\nrm{\vartheta}_{H^2}^2+a_1X_1+C\bigl(\nrm{\be}_{H^1}^2+\nrm{\vartheta}_{H^1}^2\bigr),
\]
with
\[
a_1:=C\bigl(\nrm{\hat\bu}_{H^2}^2+\nrm{\hat\bu}_{H^2}^4+\nrm{\hat\theta}_{H^2}^2+\nrm{\hat\theta}_{H^2}^4\bigr)
\le C\Bigl(1+\sup_t\nrm{\hat\bu}_{H^2}^2+\sup_t\nrm{\hat\theta}_{H^2}^2\Bigr)\bigl(\nrm{\hat\bu}_{H^2}^2+\nrm{\hat\theta}_{H^2}^2\bigr),
\]
and \eqref{eq:integr} and \eqref{eq:steadybound} give $\int_0^\infty a_1\,\dd t<\infty$.

The quadratic terms satisfy, with the same inequalities,
\[
\nrm{B(\be,\be)}\le C\nrm{\be}_{H^1}\nrm{\be}_{H^2},\qquad
\nrm{B(\be,\vartheta)}\le C\bigl(\nrm{\be}_{H^1}+\nrm{\vartheta}_{H^1}\bigr)\bigl(\nrm{\be}_{H^2}+\nrm{\vartheta}_{H^2}\bigr).
\]
Under \eqref{eq:boot},
\[
\nrm{B(\be,\be)}+\nrm{B(\be,\vartheta)}\le C\delta_0\bigl(\nrm{\be}_{H^2}+\nrm{\vartheta}_{H^2}\bigr).
\]
We require $C\delta_0\le\frac18\min(\nu_*,c\Lambda)$, and then
\[
|R_{\mathrm{quad}}|\le\frac{\nu_*}8\nrm{A_1\be}^2+\frac{c\Lambda}8\nrm{\vartheta}_{H^2}^2 .
\]

The source satisfies
\[
|\ip{\nabla\partial_tp_s}{\nabla\zeta}|\le g^{-1/2}\nrm{\nabla\partial_tp_s}X_1^{1/2}\le\frac12\nrm{\nabla\partial_tp_s}\bigl(X_1+g^{-1}\bigr).
\]
Lemma~\ref{lem:elliptic}(a) and the Robin condition give the coercivity
\begin{equation}\label{eq:X1coer}
X_1\ge c\bigl(\nrm{\be}_{H^1}^2+\nrm{\vartheta}_{H^1}^2\bigr).
\end{equation}
Inserting these estimates in \eqref{eq:X1a}, we obtain
\[
\frac{\dd X_1}{\dd t}+c\bigl(\nrm{\be}_{H^2}^2+\nrm{\vartheta}_{H^2}^2\bigr)\le2\bigl(a_1+\nrm{\nabla\partial_tp_s}\bigr)X_1
+C\bigl(\nrm{\be}_{H^1}^2+\nrm{\vartheta}_{H^1}^2\bigr)+\frac1g\nrm{\nabla\partial_tp_s} .
\]
The coefficient of $X_1$ lies in $L^1(0,\infty)$ by Proposition~\ref{prop:rigid}. The integral of the second term on the right is
bounded by $CK_0/g$ owing to Lemma~\ref{lem:errL2}, and that of the last term by $C_0/g$. As
$X_1(0)=0$, Gr\"onwall's inequality gives the bound with
\[
K_1:=C(K_0+C_0)\exp\Bigl(2\int_0^\infty\bigl(a_1+\nrm{\nabla\partial_tp_s}\bigr)\dd t\Bigr),
\]
and integration bounds the dissipation integral.
\end{proof}

\subsection{Proof of Theorem~\ref{thm:froude} and Corollary~\ref{cor:finite}}\label{subsec:proofthm}

\begin{proposition}[Comparison with the rigid lid]\label{prop:compare}
Let $Q$, $\bv_0$, $T_0$ and $\eta_0$ satisfy the hypotheses of Theorem~\ref{thm:froude}, and let $(\bu,\theta,p_s)$ be
the solution of \eqref{eq:rigid} with the data $(\bv_0,T_0)$ and the heat source $Q$. There are constants $K$
and $g_0$, depending on $(\bv_0,T_0)$ and $Q$ but not on $g$, such that for every $g\ge g_0$ the strong solution
of \eqref{eq:mom}--\eqref{eq:bc} with the data $(\bv_0,T_0,\eta_0)$ exists for all $t\ge0$ and satisfies
\begin{equation}\label{eq:froude}
\sup_{t\ge0}\Bigl(\nrm{\bv-\bu}_{H^1}^2+\nrm{T-\theta}_{H^1}^2+g\,\Bigl\|\eta-\frac{p_s}{g}\Bigr\|_{H^1(M)}^2\Bigr)\le\frac Kg .
\end{equation}
\end{proposition}
\begin{proof}
The proof shows by a continuity argument that \eqref{eq:boot} holds on $[0,T^\dagger)$, and then that the norm
in \eqref{eq:blowup} stays bounded, which gives $T^\dagger=\infty$. Let $c$ be the constant in \eqref{eq:X1coer}, and let
\[
g_0:=\frac{4K_1}{c\,\delta_0^2},\qquad g\ge g_0 .
\]

\Step1 The set of $t^*<T^\dagger$ for which \eqref{eq:boot}
holds on $[0,t^*]$ contains a neighbourhood of $0$, because the differences vanish at $t=0$ and are continuous in
$H^1$. On such an interval, Lemma~\ref{lem:errH1} gives
\[
\nrm{\be}_{H^1}^2+\nrm{\vartheta}_{H^1}^2\le\frac1cX_1\le\frac{K_1}{cg}\le\frac{\delta_0^2}4,
\]
and \eqref{eq:boot} holds with $\delta_0/\sqrt2$ in place of $\delta_0$. Continuity extends \eqref{eq:boot} to
$[0,T^\dagger)$. Lemmas~\ref{lem:errL2} and~\ref{lem:errH1} then hold on $[0,T^\dagger)$ with constants independent
of $T^\dagger$. As
\[
g\nrm{\zeta}^2\le X_0,\qquad g\nrm{\nabla\zeta}^2\le X_1,\qquad\nrm{\be}_{H^1}^2+\nrm{\vartheta}_{H^1}^2\le\frac{X_1}c,
\]
this is \eqref{eq:froude} with $K:=(1+1/c)(K_0+K_1)$.

\Step2 Suppose $T^\dagger<\infty$. The elevation
satisfies $g\nabla\eta=\nabla p_s+g\nabla\zeta$ and
\[
\nrm{g\nabla\zeta}=g^{1/2}\bigl(g\nrm{\nabla\zeta}^2\bigr)^{1/2}\le K_1^{1/2},
\]
and \eqref{eq:pressure} bounds $g\nrm{\nabla\eta}$ and $\nrm{\eta}_{H^1}$ on $[0,T^\dagger)$. For the time derivative
we use \eqref{eq:E2}. As $\nabla\cdot\bar\bv=\nabla\cdot\bar\be$, \eqref{eq:trace} and \eqref{eq:boot} estimate the surface
term:
\[
S\le C\nrm{\nabla\cdot\bar\be}_{L^2(M)}\bigl(\nrm{\bv_t(\cdot,0)}^2_{L^4(M)}+\nrm{T_t(\cdot,0)}^2_{L^4(M)}\bigr)
\le C\delta_0\bigl(\nrm{\bv_t}_{H^1}^2+\nrm{T_t}_{H^1}^2\bigr).
\]
For $2\Lambda C\delta_0\le c/2$ the dissipation in \eqref{eq:E2} absorbs $2\Lambda S$.
The coefficient $a$ of \eqref{eq:E2} lies in $L^1(0,T^\dagger)$, because $\bv=\bu+\be$, $T=\theta+\vartheta$, the norms
$\nrm{\bu}_{H^2}$ and $\nrm{\theta}_{H^2}$ are bounded, and
\[
\int_0^{T^\dagger}\bigl(\nrm{\be}_{H^2}^2+\nrm{\vartheta}_{H^2}^2\bigr)\dd t\le\frac{K_1}g .
\]
At
$t=0$ the equations give $\bv_t(0)=\bu_t(0)$, $T_t(0)=\theta_t(0)$ and $\eta_t(0)=0$, and the source term of \eqref{eq:E2} is bounded
as in \eqref{eq:srcQ}, with $T_t$ in place of $\theta_t$. Gr\"onwall's inequality bounds
$\nrm{\bv_t}+\nrm{T_t}$ on $[0,T^\dagger)$. Estimate \eqref{eq:E3} has a coefficient and a forcing in
$L^1(0,T^\dagger)$ and bounds $\nrm{\partial_z\bv}_{H^1}$. Estimates \eqref{eq:E4} and \eqref{eq:E4T} bound
$\nrm{\bv}_{H^2}+\nrm{T}_{H^2}$. This contradicts \eqref{eq:blowup}, and $T^\dagger=\infty$.
\end{proof}

\begin{proof}[Proof of Theorem~\ref{thm:froude}]
Let $g\ge g_0$, with $g_0$ from Proposition~\ref{prop:compare}, and let $(\bv,T,\eta)$ be the global strong solution
given there; Theorem~\ref{thm:local} gives uniqueness and continuous dependence on every bounded time interval.
The bound \eqref{eq:uniform} follows from Lemma~\ref{lem:three}, whose coefficients are integrable on $(0,\infty)$
once the steady state is subtracted. In this proof $C$ depends also on $(\bv_0,T_0)$ and $Q$, and not on $g$ or $t$.

\Step1 As $\bv=\bu+\be$ and $T=\theta+\vartheta$, \eqref{eq:integr} and \eqref{eq:froude} give
\begin{equation}\label{eq:H1unif}
\sup_{t\ge0}\bigl(\nrm{\bv}_{H^1}+\nrm{T}_{H^1}\bigr)\le C .
\end{equation}
The elevation satisfies
\[
g\nabla\eta=\nabla p_s+g\nabla\zeta,\qquad\nrm{g\nabla\zeta}\le K^{1/2},
\]
by \eqref{eq:froude}, and \eqref{eq:pressure} and \eqref{eq:integr} bound $\nrm{\nabla p_s}$. As $\int_M\eta=0$, Poincar\'e's
inequality yields
\begin{equation}\label{eq:etaunif}
\sup_{t\ge0}g\nrm{\eta}_{H^1(M)}\le C .
\end{equation}

\Step2 Let $(\bu_\infty,\theta_\infty)$ be the steady state of
Proposition~\ref{prop:steady} for the heat source $Q_\infty$, and let
\[
\hat\bv:=\bv-\bu_\infty=\hat\bu+\be,\qquad\hat T:=T-\theta_\infty=\hat\theta+\vartheta,\qquad
\hat a:=\nrm{\hat\bv}_{H^1}^2\nrm{\hat\bv}_{H^2}^2+\nrm{\hat T}_{H^1}^2\nrm{\hat T}_{H^2}^2 .
\]
The
bound \eqref{eq:integr}, Lemma~\ref{lem:errH1} and \eqref{eq:H1unif} give
\[
\int_0^\infty\hat a\,\dd t\le\sup_{t\ge0}\bigl(\nrm{\hat\bv}_{H^1}^2+\nrm{\hat T}_{H^1}^2\bigr)\int_0^\infty\bigl(\nrm{\hat\bv}_{H^2}^2+\nrm{\hat T}_{H^2}^2\bigr)\dd t\le C .
\]
We follow the proof of \eqref{eq:E2}. In the terms $B(\bv_t,\bv)$ and $B(\bv_t,T)$ we split $\bv=\bu_\infty+\hat\bv$ and
$T=\theta_\infty+\hat T$. The parts with $\hat\bv$ and $\hat T$ are estimated by Lemma~\ref{lem:transport}(a) with the
coefficients $\hat\bv$ and $\hat T$. The parts with $\bu_\infty$ and $\theta_\infty$ are estimated by
Lemma~\ref{lem:transport}(b) and \eqref{eq:steadybound}, and for $q_0$ small the dissipation absorbs them. The surface
term $2\Lambda S$
is absorbed as in Step~2 of the proof of Proposition~\ref{prop:compare}, because \eqref{eq:boot} holds for all
$t\ge0$. Let
\[
W:=\nrm{\bv_t}^2+g\nrm{\eta_t}^2+\Lambda\nrm{T_t}^2 .
\]
As $\partial_tQ=\partial_tQ_1$ and $\nrm{T_t}\le W^{1/2}$, we obtain
\[
\frac{\dd W}{\dd t}\le C\hat a\,W+2\Lambda\nrm{\partial_tQ_1}\,W^{1/2}.
\]
Young's inequality gives
\[
2\Lambda\nrm{\partial_tQ_1}W^{1/2}\le\Lambda\nrm{\partial_tQ_1}(1+W),
\]
and Gr\"onwall's inequality yields
\[
W(t)\le\Bigl(W(0)+\Lambda\int_0^\infty\nrm{\partial_tQ_1}\,\dd s\Bigr)\exp\Bigl(\int_0^\infty\bigl(C\hat a+\Lambda\nrm{\partial_tQ_1}\bigr)\dd s\Bigr).
\]
At $t=0$ we have $\bv_t(0)=\bu_t(0)$, $T_t(0)=\theta_t(0)$ and $\eta_t(0)=0$, and $W(0)$ does not depend on $g$. Hence
\begin{equation}\label{eq:dtunif}
\sup_{t\ge0}\bigl(\nrm{\bv_t}+\nrm{T_t}\bigr)\le C .
\end{equation}

\Step3 Let
\[
y_3:=\ip{\bv_z}{A_1\bv_z}.
\]
The estimate \eqref{eq:E3} has the form
\[
\frac{\dd y_3}{\dd t}\le\gamma y_3+\beta,\qquad\gamma:=C\bigl(1+\nrm{\bv}_{H^1}^2\bigr)\nrm{\bv}_{H^2}^2,\qquad\beta:=C\bigl(\nrm{\bv_z}^2+\nrm{T}_{H^1}^2\bigr).
\]
As
\[
\nrm{\bv}_{H^2}^2\le2\nrm{\bu}_{H^2}^2+2\nrm{\be}_{H^2}^2,\qquad y_3\le C\nrm{\bv}_{H^2}^2,
\]
the estimates \eqref{eq:integr}, \eqref{eq:H1unif} and Lemma~\ref{lem:errH1} give
\[
\int_t^{t+1}\bigl(\gamma+\beta+y_3\bigr)\dd s\le C\qquad(t\ge0).
\]
The uniform Gr\"onwall lemma~\cite[Ch.~III, Lemma~1.1]{TemamIDS} gives $y_3(t)\le C$ for $t\ge1$. On $[0,1]$
Gr\"onwall's inequality applied to \eqref{eq:E3} gives the same bound, with $y_3(0)\le C\nrm{\bv_0}_{H^2}^2$. As in the
proof of \eqref{eq:H2byZ}, $y_3\ge c\nrm{\bv_z}_{H^1}^2$, and we obtain
\begin{equation}\label{eq:zunif}
\sup_{t\ge0}\nrm{\partial_z\bv}_{H^1}\le C .
\end{equation}

\Step4 The estimate \eqref{eq:E4}, together with \eqref{eq:H1unif}, \eqref{eq:etaunif},
\eqref{eq:dtunif} and \eqref{eq:zunif}, bounds $\nrm{\bv}_{H^2}$ uniformly in $t$. Step~7 of the proof of
Proposition~\ref{prop:rigid} estimates $\nrm{Q_1(t)}$, and
\[
\nrm{Q(t)}\le q_0+\nrm{Q_1(t)}\le C .
\]
The estimate \eqref{eq:E4T}
then bounds $\nrm{T}_{H^2}$ uniformly in $t$. Together with \eqref{eq:etaunif}, this proves \eqref{eq:uniform}.
\end{proof}

\begin{proof}[Proof of Corollary~\ref{cor:finite}]
Let $t_1>0$. Proposition~\ref{prop:rigid}(i) bounds $\nrm{\bu}_{H^2}+\nrm{\theta}_{H^2}$ on $[0,t_1]$ and gives
$\int_0^{t_1}\nrm{\partial_tp_s}_{H^1(M)}\dd t<\infty$. We repeat the proofs of Lemmas~\ref{lem:errL2} and~\ref{lem:errH1} on
intervals $[0,t^*]\subset[0,\min(t_1,T^\dagger))$, with $\bu_\infty=0$, $\theta_\infty=0$, $\hat\bu=\bu$ and $\hat\theta=\theta$. The
conditions on $q_0$ are then not needed, and the coefficients $a_0$, $a_1$ and $\nrm{\nabla\partial_tp_s}$ are integrable on
$(0,t_1)$. The proofs give the bounds of both lemmas with constants $K_0(t_1)$ and $K_1(t_1)$ that depend on $t_1$
and not on $g$ or $t^*$. Let
\[
g_{t_1}:=\frac{4K_1(t_1)}{c\,\delta_0^2},\qquad g\ge g_{t_1}.
\]
Step~1 of the proof of Proposition~\ref{prop:compare} shows that \eqref{eq:boot} holds on $[0,\min(t_1,T^\dagger))$, and Step~2 shows that
$\nrm{\bv}_{H^2}+\nrm{T}_{H^2}$ and $g\nrm{\nabla\eta}$ are bounded there by constants that depend on $t_1$ and not on
$g$. Hence $T^\dagger>t_1$. Poincar\'e's inequality for $\eta$ gives \eqref{eq:uniform} on $[0,t_1]$ with a constant
$K_{t_1}$.
\end{proof}

\begin{remark}[Other side-wall conditions]\label{rem:walls}
The proof of Lemma~\ref{lem:errH1} uses the wall condition in one place, the orthogonality \eqref{eq:orth} of
$\nabla^\perp\curl\bar\be$ to gradients. Under the condition $\partial_{\bn}\bv\times\bn=0$ of Cao and Titi the vorticity on
the wall equals $\kappa\,\bv\cdot\boldsymbol\tau$ by the boundary formula for $\curl$ in the proof of Lemma~\ref{lem:walls}.
The cancellation then leaves the boundary term
\[
-gh\ip{\nabla\zeta}{\nabla^\perp\curl\bar\be}_M=gh\int_{\partial M}\zeta\,\partial_\tau\bigl(\kappa\,\bar\be\cdot\boldsymbol\tau\bigr)\dd s ,
\]
and the trace theorem gives
\[
gh\Bigl|\int_{\partial M}\zeta\,\partial_\tau\bigl(\kappa\,\bar\be\cdot\boldsymbol\tau\bigr)\dd s\Bigr|\le Cg\nrm{\zeta}_{H^1}\nrm{\be}_{H^2}.
\]
This adds $Cg$ to the coefficient of $X_0+X_1$
in the Gr\"onwall inequality, and the argument does not close on curved walls. On straight walls the two conditions
coincide.

Under the no-slip condition $\bv=0$ on $\partial M\times(-h,0)$ the orthogonality \eqref{eq:orth} fails as well. The
cancellation can be recovered with the multiplier $A_1\be+\nabla p_S(\bar\be)$, where $\nabla p_S(\bar\be)$ is the
gradient part of $\Delta\bar\be-\nabla\nabla\cdot\bar\be$ in the Helmholtz decomposition of $L^2(M)^2$. For fields that
vanish on $\partial M$ this gradient is bounded by the horizontal viscosity, by the estimate of Liu, Liu and
Pego~\cite{LLP07}, and
\[
\ip{g\nabla\zeta}{A_1\be+\nabla p_S(\bar\be)}=-gh\ip{\nabla\zeta}{\nabla\nabla\cdot\bar\be}_M .
\]
The
term $h\ip{\partial_t\bar\be}{\nabla p_S(\bar\be)}_M$ that replaces the time derivative of $\ip{\be}{A_1\be}$ requires an
energy estimate for $\partial_t\be$, and this estimate requires two further time derivatives of the rigid-lid
solution. The no-slip case is not treated here.
\end{remark}

\end{document}